%% file: convexity.tex
\documentclass[11pt,reqno,a4paper]{amsart}
\usepackage{amssymb}
\usepackage{amsmath}
\usepackage{amsthm}
\usepackage[shortlabels, inline]{enumitem}
\usepackage{graphicx}
\usepackage[verbose]{wrapfig}
\usepackage{xcolor}
\usepackage{etoolbox}
\usepackage[margin=1in,marginpar=0.75in]{geometry}
\usepackage[textsize=tiny]{todonotes}

\usepackage{mathtools}
\usepackage{IEEEtrantools}
\usepackage[utf8]{inputenc}
\usepackage[T1]{fontenc} 
\usepackage[backend=biber]{biblatex}
\usepackage[final,unicode, colorlinks=true]{hyperref}
\input preambleMR\let\varnothing\emptyset
\let\coloneqq\eqdef
\let\eqqcolon\Eqdef
\let\subset\subseteq

\let\sharp\#

\begin{document}

\author{David Hru\v{s}ka, Du\v{s}an Pokorn\'y and Martin Rmoutil}
\title{On removable sets for convex functions II}


\email{hruska@karlin.mff.cuni.cz, dpokorny@karlin.mff.cuni.cz, rmoutil@karlin.mff.cuni.cz}


\date{\today}

\begin{abstract}

    A closed set $F\subseteq \R^n$ is said to be $c$-removable if any continuous function $f\colon \R^n\to \R$ that is locally convex on the complement of $F$ is necessarily convex everywhere. The three main results of this paper are about this notion: first, we study two classes of sets - graphs of Lipschitz functions and Cartesian products - and provide a characterization of $c$-removability in those two special cases. The first one, in particular, provides an example of nontrivial $c$-removable continuum in the plane. Second, we give an example of non-$c$-removable discontinuum that is minimal from the point of view of measure (it is contained in a curve of finite length).
\end{abstract}

\maketitle%
\section{Introduction}%
\input intro

\section{General preliminaries}%
\input prelim

\section{Removable continuum}
\input funkce
 %
\section{Convex removability of cartesian products}
\input products
\section{Non-$c$-removable discontinuum}%
\input curve

\section*{Declaration on the use of AI}
We declare that AI tools were not used in any way, in particular not to derive the results contained in this paper, to search for resources, nor for language proofing. The mathematical work in this paper has been done for several years and we postponed its publication for reasons of polishing the manuscript, and reasons of a personal nature.

%
\printbibliography%

\end{document}

%% file: preambleMR.tex
\newcommand{\eps}{\varepsilon}%
\let\phi\varphi%
\newcommand{\setsep}{;\ }%
\let\leq\leqslant%
\let\geq\geqslant%
\newcommand{\N}{\mathbb{N}}%
\newcommand{\R}{\mathbb{R}}%
\newcommand{\HH}{\mathcal{H}}%
\newcommand{\KK}{\mathcal{K}}%
\newcommand{\LL}{\mathcal{L}}%
\newcommand{\NN}{\mathcal{N}}%
\newcommand{\abs}[1]{\left\lvert#1\right\rvert}%
\newcommand{\diam}{\operatorname{diam}}%
\newcommand{\dist}{\operatorname{dist}}%
\newcommand{\conv}{\operatorname{conv}}%
\newcommand{\graph}{\operatorname{graph}}%
\newcommand{\sgn}{\operatorname{sgn}}%
\newcommand{\Lip}{\operatorname{Lip}}%
\newcommand{\Int}{\operatorname{Int}}%
\newcommand{\ord}{\operatorname{ord}}%
\newcommand{\spa}{\operatorname{span}}
\newcommand*{\bigchi}{\mbox{\large$\chi$}}%
\newcommand{\vect}[1]{\boldsymbol{#1}}
\newcommand{\uv}[1]{``{#1}"}
\newcommand{\bigs}[1]{\scalebox{1.2}{\ensuremath#1}}%
\newcommand{\bra}[1]{\left({#1}\right)}%
\newcommand{\BBra}[1]{\Bigl({#1}\Bigr)}%
\newcommand{\Bbra}[1]{\bigl({#1}\bigr)}%
\newcommand{\bbra}[1]{\bigs({#1}\bigs)}%
\newcommand{\babs}[1]{\bigs|{#1}\bigs|}%
\newcommand{\Babs}[1]{\bigl|{#1}\bigr|}%
\newcommand{\BBabs}[1]{\Bigl|{#1}\Bigr|}%
\newcommand{\dx}[1][]{
   \ifthenelse{ \equal{#1}{} }%
      {\ensuremath{\,\mathrm{d}x}}%
      {\ensuremath{\,\mathrm{d}#1}}%
}%
\newcommand*\dd{\mathop{}\!\mathrm{d}}

\newcommand{\eqdef}{\mathrel{\mathop:}=}%
\newcommand{\Eqdef}{=\mathrel{\mathop:}}%
\definecolor{olive}{rgb}{0.3, 0.4, .1}%
\definecolor{fore}{RGB}{249,242,215}%
\definecolor{back}{RGB}{51,51,51}%
\definecolor{title}{RGB}{255,0,90}%
\definecolor{dgreen}{rgb}{0.,0.5,0.}%
\definecolor{gold}{rgb}{1.,0.84,0.}%
\definecolor{JungleGreen}{cmyk}{0.99,0,0.52,0}%
\definecolor{BlueGreen}{cmyk}{0.85,0,0.33,0}%
\definecolor{RawSienna}{cmyk}{0,0.72,1,0.45}%
\definecolor{Magenta}{cmyk}{0,1,0,0}%
\newtheorem{theorem}{Theorem}[section]%
\newtheorem{proposition}[theorem]{Proposition}%
\newtheorem{lemma}[theorem]{Lemma}%
\newtheorem{cor}[theorem]{Corollary}%
\newcommand{\thistheoremname}{}%
\newtheorem*{genericthm*}{\thistheoremname}%
\newenvironment{specveta*}[1]%
  {\renewcommand{\thistheoremname}{#1}%
   \begin{genericthm*}}%
  {\end{genericthm*}}%
\theoremstyle{definition}%
\newtheorem{definition}[theorem]{Definition}%

\numberwithin{equation}{section} 
\numberwithin{theorem}{section}

\newcommand{\conc}{\hat{\text{ }}}
\newcommand{\IND}{\Sigma_4^*}%
\newcommand{\spoj}[3]{\textstyle{\bigwedge_{({#1},{#2})}^{#3}}}%
\newcommand{\castDk}[1]{\medskip\par\noindent\textbf{#1}}%

%% file: intro.tex
%

We are interested in a notion of removability of sets with respect to convex functions, the so-called $c$-removability (see Definition~\ref{D:cRemovable}). Intuitively, stating that a set $F\subseteq \R^n$ is $c$-removable means that it cannot ``spoil the convexity of continuous functions''. As the title suggests, this paper could be considered a continuation of the original paper \cite{MR3178292} where the second and third author introduced the notion of $c$-removability and proved some basic results about it.

\uv{Removability} -- or any kind of negligibility -- of sets can be studied from many different points of view, and indeed a plethora of such notions have been invented. From an overall perspective, these notions split into two classes depending on the way they are defined: One option is to provide a descriptive definition (using e.g. set-theoretic, geometric, topological or measure-theoretic means) such as that of sets of Lebesgue measure zero. It is then possible to study which ``exceptional sets'' have this property, i.e. are ``negligible'' in that very precise sense. An obvious example is the classical theorem of H.~Lebesgue stating that a monotone function on $\R$ is differentiable everywhere up to an (exceptional) set of Lebesgue measure zero.

The other way is to concentrate on a specific property or statement with respect to which the sets should be ``exceptional'' (or ``negligible''), and then try to find sufficient or necessary conditions in terms of set theory, geometry etc. To provide an example (that is complementary to the one above), let us consider the sets of non-differentiability of Lipschitz functions on $\R$; we denote the family of all such sets, say, by $\NN$. The mere knowledge of a set $A$ being an element of $\NN$ gives us little information about its structure. However, by the above-mentioned theorem of Lebesgue, we must have $\abs{A}=0$, and it is easy to show that $A$ must be of the type $G_{\delta\sigma}$. On the other hand, the classical theorem of Z.~Zahorski \cite[Th\'eor\`eme~3]{MR22592} states that, given a $G_{\delta\sigma}$ set $A\subseteq\R$ of Lebesgue measure zero, there exists a Lipschitz function $f\colon\R\to\R$ such that the set of non-differentiability of $f$ is precisely the set $A$. Thus a characterisation is $\NN=\{A\subseteq\R\setsep A \text{ is } G_{\delta\sigma} \text{ and Lebesgue null}\}$. 

Of course, this example is classical and, from today's perspective, quite basic. In less trivial cases, however, it is rather difficult to provide useful characterisations and sometimes such results are escaping our best efforts altogether. The notion of $c$-removable sets is one such case:

\begin{definition}  \label{D:cRemovable}
A closed set $F\subseteq \R^n$ ($n>1$) is said to be $c$-removable if any continuous function $f\colon \R^n\to\R$ that is locally convex in $\R^n\setminus F$ is necessarily convex everywhere.
\end{definition}

It is an example of the second kind of definition mentioned above. Obviously, if $A$ is $c$-removable and $B\subseteq A$ is closed, then $B$ is $c$-removable; therefore it makes sense to consider $c$-removability as a ``negligibility-type notion''. It would make us very happy if a characterisation -- e.g. in terms of geometric measure theory and/or descriptive set theory -- were discovered. Unfortunately, some of the results of the present paper seem to indicate that if such a characterisation exists at all, it is likely rather complicated, perhaps beyond usability.

In the remainder of this introduction we give a brief account of the history of this line of investigation and a brief overview of the most important related results.

\subsection{History and known results}
The study of $c$-removability essentially began already in 1938 by the work \cite{MR3533072} of L.~Pasqualini where the author claims, in particular, that any discontinuum (i.e. a totally disconnected compact set) in the plane is $c$-removable (using different terminology). His proof of this claim is, however, flawed, and the statement is false. This went unnoticed for decades despite the statement being referenced e.g. in the survey paper \cite{MR0377693}. In 2013 L.~Zaj\'i\v{c}ek, inspired by an example by Pokorn\'y that was later published (\cite{MR3269013}), discovered the error. Pokorn\'y's result states that there exists a (compactly supported) Lipschitz function on $\R^2$ that is locally convex in the complement of a discontinuum but is not convex.


The main incentive for our study of $c$-removability was probably the paper \cite{MR2585074} where a simple sufficient condition for a set to be $c$-removable is proved: it is sufficient that the set is closed and intervally thin (IT), which means, roughly speaking, that it is \uv{essentially transparent}. More precisely, a set $A\subseteq \R^n$ is IT if for any two points $x,y\in \R^n\setminus A$ and any $\eps>0$ there exist points $x'\in B(x,\eps)$, $y'\in B(y,\eps)$ such that the line segment $[x',y']$ avoids $A$. In fact, the authors J.~Tabor and J.~Tabor proved a stronger result, which says that a locally convex function defined outside a closed, IT set can be uniquely extended to the whole space and this extension is convex.
They asked whether interval thinness is also a necessary (and thus equivalent) condition for this \uv{unique extension property for convex functions} (UEP). In \cite{MR3178292} we disproved this conjecture by providing a counterexample (a set we call the Holey Devil's Staircase, which is not IT but has the UEP) and finer sufficient conditions for $c$-removability (and the UEP) that combine geometrical and measure-theoretic aspects (see \cite[Proposition~1, Theorem~1]{MR3178292}).

Note that the UEP clearly implies $c$-removability, but the converse is not clear. So, to provide a counterexample to the conjecture from \cite{MR2585074} we needed to prove slightly more than just the $c$-removability of the Holey Devil's Staircase (cf. \cite[Lemma~4.1]{MR3178292}). More to the point, the result of Tabor and Tabor that IT implies UEP essentially consists of two ingredients and can be formulated as follows:

\smallskip
\emph{Given a closed IT set $F\subseteq \R^n$ and a function $f\colon \R^n\setminus F\to \R$ that is locally convex on $\R^n\setminus F$,
\begin{enumerate}
  \item there exists unique continuous extension $\bar{f}\colon \R^n\to \R$ of $f$,
  \item which is convex on the whole $\R^n$.
\end{enumerate}}

\smallskip
The UEP of $F$ comprises exactly those two points: unique continuous extendability and (automatic) convexity. It is a worthwhile observation to make that, in this case, once \textit{(1)} has been proved, showing \textit{(2)} is almost trivial. Indeed, assuming \textit{(1)} and given an arbitrary line segment $L\subseteq \R^n$, we need to show that $\bar{f}$ is convex on $L$. There are two cases: either $L\cap F=\emptyset$, in which case $f$ is convex on $L$ almost immediately by the assumption of its local convexity away from $F$, and we are done as $f=\bar{f}$ on $L$. Or, if $L\cap F\neq \emptyset$, by the interval thinness of $F$ there exists a sequence of line segments $L_n\subseteq \R^n\setminus F$ (hence $\bar{f}$ is convex on each of them) converging to $L$, and again we obtain that $\bar{f}$ is convex on $L$, this time using a simple limit argument and continuity of $\bar{f}$.




\subsection{New results} In the remainder of this section we present the main results of the paper and provide some context. 

In our first paper on the subject, we asked, among others, the following questions (\cite[Problems~6.2 and 6.4]{MR3178292}):
\begin{enumerate}[(a)]
  \item \label{I:Problem1} Is there a totally disconnected Lebesgue null set in $\R^2$ that is not $c$-removable?
  \item \label{I:Problem2} Is there a nontrivial $c$-removable continuum in $\R^2$?
  \item \label{I:Problem3} Is Cantor dust (i.\,e. $C\times C\subset\R^2$ for $C\subset[0,1]$ denoting the classical Cantor set) $c$-removable?
\end{enumerate}
We managed to find answers to these questions -- maybe a bit surprisingly, all are positive.

\begin{theorem}\label{T:Curve}
  There exists a non-$c$-removable discontinuum (a totally disconnected compact perfect set) in $\R^2$ with finite 1-dimensional Hausdorff measure.
\end{theorem}
Of course, finite $1$-dimensional Hausdorff measure is a much stronger condition than just Lebesgue null, so this theorem more than solves Problem~\ref{I:Problem1}. In terms of Hausdorff dimension the result is actually optimal as it is observed already in \cite[Observation~4.3]{MR2585074} that \emph{any set $A\subseteq\R^d$ with $\HH^{d-1}(A)=0$ is IT}, so in particular $c$-removable.

On the other hand, it is easy to construct a closed IT set $A\subseteq \R^2$ of positive Lebesgue measure. Indeed, it is enough to consider a countable dense set of lines $\LL$ and a sufficiently thin open neighbourhood $U_L$ for each $L\in\LL$, and then set $A=[0,1]^2\setminus \bigcup_{L\in\LL}U_L$. Then $A$ is closed, and one can readily see that it is also IT; thus we can construct a $c$-removable set in $\R^2$ that has positive $2$-dimensional measure.


Theorem~\ref{T:Curve} together with the above observation indicate that measure theory alone is not likely to be able to capture the whole complexity of the problem -- not even in the realm of totally disconnected sets: On the one hand we have in $\R^2$ ``large'' (positive measure) $c$-removable sets, on the other hand we have ``small'' (finite ``length'' and totally disconnected) sets that are not $c$-removable. The same could be said about topology, with the paper \cite{MR3269013} being the first clue in that direction (an example of non-$c$-removable discontinuum -- see also the first paragraph of the previous subsection). Again, now we have a complementary result, topological in its nature, that goes in the opposite direction: a topologically ``large'' set that is $c$-removable. More precisely, we discovered (based on a suggestion by J.~Malý) the following theorem.

\begin{theorem}\label{T:Function}
  Let $U\subseteq \R^{d-1}$ be open and let $f\colon \overline{U}\to\R$ be a Lipschitz function.
   Then $\graph f\subseteq \R^d$ is $c$-removable if and only if $f|_V$ is not DC on any open convex set $V\subseteq U$.
\end{theorem}

Since there exist Lipschitz functions that are nowhere DC, this gives the positive answer to Problem~\ref{I:Problem2}: there exist nontrivial $c$-removable continua (i.e. connected compacta), e.g. the graphs of such functions.



As mentioned above, it is easy to provide an example of a $c$-removable set with positive Lebesgue measure. However, in the class of cartesian products, this property is sufficient to exclude $c$-removability as shown already in \cite{MR3178292} for two dimensions. The last result of this paper extends this fact by showing that $c$-removability for cartesian products of nowhere dense sets (which is easily seen to be a necessary condition) is in fact equivalent to negligibility with respect to the $d$-dimensional Lebesgue measure:
\begin{theorem}\label{T:Product}
  Let $d\geq 2$ be an integer and $A_1,\dots,A_d\subset\R$ be nonempty closed sets. Then the following conditions are equivalent:
  \begin{enumerate}
      \item\label{cond:product_removable} $A_1\times\cdots\times A_d\subset \R^d$ is $c$-removable,
      \item\label{cond:measure0} $\mathcal{L}\bra{A_1\times\cdots\times A_d}=0$ and at least two of the sets $A_i$ are nowhere dense in $\R$.
  \end{enumerate}

\end{theorem}

The implication $\eqref{cond:product_removable}\implies\eqref{cond:measure0}$ builds on Theorem 2 from \cite{MR3178292} and incorporates some of its general ideas into a simpler and more robust approach needed in higher dimensions. On the other hand, the implication $\eqref{cond:measure0}\implies\eqref{cond:product_removable}$ is completely new and, in particular, resolves Problem~\ref{I:Problem3}.

%% file: prelim.tex
  If $X$ is a set in any metric space, by $\overline{X}$ we denote its closure, and by $\Int(X)$ its interior. Recall that $X$ is said to be perfect, if it is closed and has no isolated points, and $X$ is totally disconnected, if all of its connected components are singletons. We use the term \emph{discontinuum} for any nonempty totally disconnected compact perfect set.  If $A$ is any set, by $\# A$ we mean the cardinality of $A$.

  In any vector space $V$, we use the symbol $0$ for the zero element and $\spa M$ for the linear span of its subset $M\subseteq V$. By a \emph{subspace} of $V$ we always mean a linear subspace, unless specified otherwise. The symbol $U(x,r)$ (resp. $B(x,r)$) denotes the open (resp. closed) ball with centre $x$ and radius $r>0$ (in $\R^d$).
  For any set $X\subseteq V$, by $\conv(X)$ we mean the convex hull of $X$.
  If $A,B\in V$ we denote the corresponding line segment by $[A,B]\eqdef \conv\bbra{\{A,B\}}$.
We will also usually write $x=(x_1,\dots,x_d)=(x',x_d)\in\R^d$ for the canonical coordinates of a point $x\in\R^d$ and its orthogonal projection $x'$ on $\R^{d-1}$.
For $d\in\N$ and any set $A\subset\R^d$ and $\varepsilon>0$ we denote by $A^{\varepsilon}:=\bigcup_{x\in A} B(x,\varepsilon)$ its \textit{open $\varepsilon$-neighbourhood}.

  For a set $A\subset\R^d$ we will use symbol $A'$ for the \textit{derivative of $A$}, in other words $A'$ is the set of all accumulation points of $A$. Note that for $A$ closed, the set $A'$ is obtained from $A$ by removing all its isolated points.
  If $\alpha$ is an ordinal number we then denote by $K^{(\alpha)}$ the \textit{$\alpha$-th Cantor-Bendixson derivative} of a closed set $K\subset\R^d$. Recall that $K^{(\alpha+1)}=(K^{(\alpha)})'$ and $K^{(\alpha)}=\bigcap_{\beta<\alpha} K^{(\beta)}$ if $\alpha$ is a limit ordinal. It is a well known fact that for a countable closed set $K\subset\R^d$ there is a (countable) ordinal $\alpha$ such that $K^{(\alpha)}=\emptyset$.

  Given an interval $I\subseteq \R$ and a curve (i.e. a continuous map) $\varphi\colon I\to \R^2$, we denote $\langle\varphi\rangle \eqdef  \varphi(I) = \{\varphi(t)\setsep t\in I\}$.  We say that a 1-to-1 curve $\varphi\colon I\to \R^2$ is a \emph{parametrization by length (of $\langle \varphi \rangle$)} if for each subinterval $J\subseteq [a,b]$, $\abs{J}=\HH^1(\varphi (J))$. We say that $\varphi\colon [0,1]\to\R^2$ is a \emph{normalized parametrization (of $\langle \varphi \rangle$)} if for each subinterval $J\subseteq [0,1]$ we have $\abs{J}\cdot \HH^1(\varphi([0,1]))= \HH^1(\varphi (J))<\infty$. It is obvious that if $\varphi\colon[a,b]\to\R^2$ is a parametrization by length of $\langle \varphi \rangle$, then $\tilde{\varphi}\colon [0,1]\to \R^2$, defined for $t\in[0,1]$ as $\tilde{\varphi}(t)\eqdef \varphi(a+(b-a)t)$, is a normalized parametrization of $\langle \varphi \rangle = \langle \tilde{\varphi} \rangle$. If $L$ is a finite union of line segments, we write $\ell(L)$ for $\HH^1(L)$ and, similarly, if $\varphi$ is a 1-to-1 broken line (i.e. a 1-to-1 parametrization of a finite union of line segments), we write $\ell(\varphi)$ for $\HH^1(\langle\varphi\rangle)$.

   If $f\colon A\to\R$ is a function, we write $\|f\|_B$ for $\sup_{x\in A\cap B}\abs{f(x)}$ or simply $\|f\|$ for $\sup_{x\in A}\abs{f(x)}$. Similarly, for a curve $\varphi\colon I\to \R^d$ we write $\|\varphi\| = \sup_{t\in I} \abs{\varphi(t)}$ (here $\abs{\cdot}$ stands for the Euclidean norm in $\R^d$). By affine function $\R^2\to\R$ we mean any function whose graph is contained in a plane in $\R^3$; a function is called piece-wise affine if it is continuous and its graph is contained in the union of finitely many planes.

  We shall work mostly in a Euclidean space $\R^d$ with the standard scalar product $u\cdot v$ and norm $\abs{u}$, $u,v\in\R^d$. The unit sphere in $\R^d$ will be denoted by $S^{d-1}$. We denote by $\Pi_V$  the orthogonal projection onto $V$, a subspace of $\R^d$.

  A map $f$ from (a subset of) $\R^n$ to $\R^m$ is said to be $K$-Lipschitz if $K\in[0,\infty)$ and for all $x,y$ from the domain of $f$ we have $\abs{f(x)-f(y)}\leq K\abs{x-y}$; we say $f$ is Lipschitz, if it is $K$-Lipschitz for some $K$, and any such $K$ is called a Lipschitz constant of $f$. The optimal smallest Lipschitz constant is denoted $\displaystyle\Lip(f)=\min\{K\setsep f\text{ is } K\text{-Lipschitz}\}=\sup_{x,y} \frac{\abs{f(x)-f(y)}}{\abs{x-y}}$.

A real-valued function defined on a convex open subset of a linear space is said to be DC (\textit{delta convex}) if it is the difference of two convex functions. A mapping $F$ from a convex open subset of a linear space $X$ to a linear space $Y$ will be called DC if $\varphi\circ F$ is a DC function for every linear mapping $\varphi\colon X\to \R$.

  Let $U\subseteq \R^d$ be open and $f$ be a real function, defined at least in $U$. We say $f$ is locally convex on $U$ if it is convex on any convex subset of $U$. Furthermore, we say that $f$ is separately convex on $U$ if it is convex on every line segment in $U$ that is parallel to some coordinate axis. Note that if a function is separately convex on $U$, it is locally Lipschitz on $U$, but unlike a convex function it might not have directional derivatives (see \cite{KP} for more on separate convexity). 

The symbol $D_{v}f(x)$ (resp. $D_{v}^+f(x)$) will denote the directional (resp. upper directional) derivative in the direction $v\in S^{d-1}$ of $f$ at a point $x$, that is
$$
D_{v}f(x)=\lim_{t\to 0+}\frac{f(x+tv)}{t},\quad
D_{v}f(x)=\limsup_{t\to 0+}\frac{f(x+tv)}{t}.
$$

%% file: funkce.tex
In this section, we aim to prove Theorem~\ref{T:Function}.

\subsection{Some lemmas}
We will need the following two results that appeared in \cite{KP} and \cite{PRZ}.
\begin{proposition}[{\cite[Proposition~3.1]{KP}}]\label{prop:corners}
	Let $d\geq 1$.
	Suppose that $f:\R^d\to\R$ is a separately convex function.
	Then
	$$
	D^+_{v}f(x)\geq -D^+_{-v}f(x)
	$$
	for every direction $v\in S^{d-1}$ and $x\in\R^d$.
\end{proposition}

\begin{lemma}[{\cite[Lemma~2.7]{PRZ}}]\label{L:twoDCgraphs}
	Let $0<k<d$, $W$ and $Z$ be two $k$-dimensional subspaces of $\R^d$ and let $G\subset W$ and $H\subset Z$ be open.
	Suppose that there are two Lipschitz functions $f:G\to W^\bot$ and $g:H\to Z^\bot$
	such that $\{s+f(s)\setsep s\in G\}=\{t+g(t)\setsep t\in H\}\eqqcolon  S$  and suppose that $f$ is locally DC.
	Then $g$ is locally DC.
\end{lemma}

\bigskip
The following lemma covers the main argument for the easier implication of Theorem~\ref{T:Function}.
\begin{lemma}\label{L:extension}
	Let $V$ be an open convex set in $\R^{d-1}$ and $g,h$ two convex functions on $V$.
	Then the function $F:V\times \R\to \R$ defined as
	\begin{equation*}
	F(x',x_d)=-\abs{g(x')-h(x')-x_d}+g(x')+h(x')
	\end{equation*}
	is locally convex on $(V\times \R)\setminus\graph(g-h)$.
\end{lemma}
\begin{proof}
	The lemma follows immediately from the fact that $F(x',x_d)=2h(x')+x_d$ on the open set $\{(x',x_d)\in V\times \R\setsep  g(x')-h(x')-x_d>0\}$
	and $F(x',x_d)=2g(x')-x_d$ on $\{(x',x_d)\in V\times \R\setsep  g(x')-h(x')-x_d<0\}$. 
\end{proof}

\bigskip The next elementary lemma presents an equivalent characterization of convexity for continuous functions.
\begin{lemma}\label{L:onePoint}
	Let $K$ be a convex set in $\R^d$ and let $f:K\to\R$ be a continuous function such that for any $a,b\in K$ there is some $z\in (a,b)$ satisfying $\abs{b-a}f(z)\leq \abs{b-z}f(a)+\abs{z-a}f(b)$. Then $f$ is convex on $K$.
\end{lemma}
\begin{proof}
	Since $f$ is convex on $K$ if and only if it is convex on every  line segment contained in $K$, it is enough to consider the special case of $K$ being an interval $I\subset\R$.
	
	Aiming for a contradiction suppose that there are three points $x<u<y\in I$ such that $(y-x)f(u)> (y-u)f(x)+(u-x)f(y)$.
	Without any loss of generality we can assume that $f(x)=f(y)=0$ and so $f(u)>0$.
	By continuity of $f$, there are two points $x\leq a<u<b\leq y$ such that $f(a)=f(b)=0$ and $f>0$ on $(a,b)$. But this is not possible due to the assumptions of the lemma.
\end{proof}

\bigskip The following lemma is crucial for the more difficult implication of Theorem~\ref{T:Function}. Loosely speaking, it provides a sufficient condition for a function $F:\R^{d-1}\to \R$ to be DC in terms of existence of a function $G$ defined on $\R^d$ with a \uv{ridge-shaped} graph which breaks precisely on the graph of $F$, is sufficiently steep and locally convex outside of the graph of $F$.
\begin{lemma}\label{L:edgeToDC}
	Suppose that $V\subset\R^{d-1}$ is an open and convex set, $F:V\to\R$ is continuous and $G:V\times\R\to\R$ is continuous on $V\times\R$ and locally convex on $V\times\R\setminus\graph F$. Assume that for every $x\in V$ and $y\in\R\setminus\{F(x)\}$ we have
	\begin{equation}\label{L:derivative_condition}
	    \sgn\bbra{y-F(x)}D_{\vect{e}_d}G(x,y)\leq -1.
   	\end{equation}   Then $F$ is DC on $V$.
\end{lemma}
\begin{proof}
    In this proof, we are going to work with multiple points from $V\times\R\subset\R^d$ and perform computations involving their corresponding coordinates. To make these computations easier to read, we will denote points in $\R^d$ by uppercase letters, while elements of $V$ will be denoted by lowercase letters. The $d$-th coordinate of a point $P\in\R^d$ will then be denoted by $P_d$.
    
	Function $F$ can be simply expressed as $(F+H)-H$, where $H:U\to\R$ is defined as $H(x)=G\bbra{x,F(x)}$ and so we are done if we can prove that both $H$ and $F+H$ are convex on $V$.	To do that, pick $a,b\in V$; aiming to use Lemma~\ref{L:onePoint} we want to prove that there is a point $z\in(a,b)$ such that both
	\begin{equation}\label{eq:inequalityForH}
	\abs{b-a}H(z)\leq \abs{b-z}H(a)+\abs{z-a}H(b)
	\end{equation}
	and
	\begin{equation}\label{eq:inequalityForHplusF}
	\abs{b-a}(F+H)(z)\leq \abs{b-z}(F+H)(a)+\abs{z-a}(F+H)(b)
	\end{equation}
	hold. The idea is to pick $z\in(a,b)$ so that, denoting 
\begin{align*}
&&X\coloneqq (a,F(a)),\quad A&\coloneqq \left(a,F(z)-\frac{F(b)-F(a)}{\abs{b-a}}\abs{a-z}\right),\qquad\qquad\quad
\\&&Y\coloneqq (b,F(b)),\quad B&\coloneqq \left(b,F(z) +\frac{F(b)-F(a)}{\abs{b-a}} \abs{b-z}\right),\qquad\qquad\quad
\end{align*}
$G$ would be convex on the segment $[A,B]$. This can be deduced from local convexity and continuity of $G$ on $V\times\R\subset\R^d$ only if $[A,B]$ is a tangent to $\graph F$ which in turn we achieve analogously as in a standard proof of the mean value theorem. Let us define $f:[0,1]\to\R$ by
\begin{equation*}
\varphi(t)\coloneqq F\bbra{(1-t)a+tb}-t\bbra{F(b)-F(a)}-F(a)
\end{equation*}
and observe that as $F$ is continuous, $\varphi$ is continuous as well and so there is some $0<t<1$ such that $\varphi$ attains either global maximum or global minimum at $t$.
Pick one such $t$ and set
\begin{equation*}
z\coloneqq(1-t)a+tb\in (a,b),
\end{equation*}
It is easy to check that
\begin{equation}\label{eq:zetOnLine}
(z,F(z))=\frac{\abs{b-z}A+\abs{z-a}B}{\abs{a-b}}
\end{equation} and that $G$ is convex on segments $[A,B]$, $[A,X]$ and $[B,Y]$.

\bigskip
We now proceed by proving that \eqref{eq:inequalityForH} and \eqref{eq:inequalityForHplusF} hold. Both inequalities are proved using similar ideas, let us start with \eqref{eq:inequalityForH}, which is simpler. Recall that if $f:\R \to\R$ is continuous on $\R$ and convex on $(-\infty,x_0)$ and on $(x_0,\infty)$, then $f'_+(x)$ (the right derivative\footnote{The asymmetrical choice of the right derivative both here and in the statement of the lemma is somewhat arbitrary as the same holds for left derivative or any number in between as well.} at $x$) exists and satisfies $$f(x)\leq f(x_0)+(x-x_0)f'_+(x)\quad\text{for every}~x\in \R.$$ Using this fact for $G$ restricted to vertical lines together with \eqref{L:derivative_condition} and convexity of $G$ on the above mentioned segments, it follows that
\begin{equation*}
\begin{aligned}
\abs{b-a}H(z)&=\abs{b-a}G(z,F(z))=\abs{b-a}G\left(\frac{\abs{b-z}A+\abs{z-a}B}{\abs{a-b}}\right)\\
&\leq \abs{b-z}G(A)+\abs{z-a}G(B)\\
&\leq \abs{b-z}\BBra{G(X)+D_{\vect{e}_d}G(A)\bbra{A_d-F(a)}}+\abs{z-a}\BBra{G(Y)+D_{\vect{e}_d}G(B)\bbra{B_d-F(b)}}\\
&\leq \abs{b-z}G(X)+\abs{z-a}G(Y)\\
&=\abs{b-z}H(a)+\abs{z-a}H(b).
\end{aligned}
\end{equation*}

\bigskip
To prove \eqref{eq:inequalityForHplusF} first note that due to \eqref{eq:inequalityForH} we only need to deal with the case
\begin{equation*}
\abs{b-a}F(z)>\abs{b-z}F(a)+\abs{x-a}F(b).
\end{equation*}
This in particular implies that $A_d>F(a)$, $B_d>F(b)$ and similarly to the previous case (using now fully the inequality \eqref{L:derivative_condition} above $\graph F$) we can write
\begin{IEEEeqnarray*}{rCl}
\abs{b-a}(F(z)+H(z))&=&\abs{b-a}F(z)+\abs{b-a}G(z,F(z))\\
&\leq&\abs{b-a}F(z)\\
&&+\abs{b-z}\BBra{G(X)+D_{\vect{e}_d}G(A)\bbra{A_d-F(a)}}\\
&&+ \abs{z-a}\BBra{G(Y)+D_{\vect{e}_d}G(B)\bbra{B_d-F(b)}}\\
&\leq& \abs{b-a}F(z)\\
&&+\abs{b-z}\left(G(X)-\left(F(z)-\frac{F(b)-F(a)}{\abs{b-a}}\abs{z-a}-F(a)\right)\right)\\
&&+\abs{z-a}\left(G(Y)-\left(F(z)+\frac{F(b)-F(a)}{\abs{b-a}}\abs{b-z}-F(b)\right)\right)\\
&=& \abs{b-a}F(z)-\abs{b-z}F(z)-\abs{z-a}F(z)\\
&&+\abs{b-z}G(X)+\abs{z-a}G(Y)\\
&&+\abs{b-z}F(a)+\abs{z-a}F(b)\\
&=&\abs{b-z}H(a)+\abs{z-a}H(b)+\abs{b-z}F(a)+\abs{z-a}F(b).
\end{IEEEeqnarray*}
So both \eqref{eq:inequalityForH} and \eqref{eq:inequalityForHplusF} hold and we can apply Lemma~\ref{L:onePoint} to obtain that both $H$ and $F+H$ are convex, which completes the proof.
\end{proof}

\bigskip
We proceed with a technical extension of the previous lemma which shows how to deduce validity of the above mentioned sufficient condition for $F$ being DC from non-convexity of $G$ in the $x_d$-direction.
\begin{lemma}\label{L:convexOnVerticalLines}
	Let $U\subset\R^{d-1}$ be an open set and $F:U\to\R$ be a continuous function which is not DC on any convex subset of $U$. Suppose that $G:U\times\R\to\R$ is continuous and locally convex function on $\bra{U\times\R}\setminus \graph F$. Then $G$ is convex on every line segment in $U\times\R$ parallel to the $x_d$-axis.
\end{lemma}

\begin{proof}
	Aiming for a contradiction suppose that there is such function $G$ which is not convex on some line segment $L$ in $U\times\R$ parallel to the $x_d$-axis. Clearly $L\cap\graph F\not=\varnothing$ and hence there is a unique point $$x=\bbra{x',F(x')}\in L\cap \graph F.$$
	Since $G$ is locally convex on $L\setminus\{x\}$ and non-convex on $L$, there exist numbers \mbox{$\alpha^-<0<\alpha^+$} such that
	\begin{equation*}
	G\bbra{(x',F(x')+\alpha^-}+G\bbra{x',F(x')+\alpha^+}<2 G\bbra{x',F(x')}.
	\end{equation*}
 	Up to addition of a linear function of the form $L(y)=p\vect{e}_d\cdot y$, $y\in\R^d$, for some $p\in\R$, we can assume that $$G\bbra{x',F(x')+\alpha^+}=G\bbra{x',F(x')+\alpha^-}<G\bbra{x',F(x')}.$$ 
  Then it follows from continuity and local convexity of $G$ on $L\setminus\{(x',F(x'))\}$ that we can multiply $G$ by some positive number and find $\alpha>0$ so that 
	\begin{equation*}
	\frac{G\bbra{x',F(x')\pm\alpha}- G\bbra{x',F(x')}}{\alpha}<-1.
	\end{equation*}
	
 Note that the transformations applied to $G$ affect neither continuity neither local convexity on $L\setminus\{(x',F(x'))\}$. 
	 In particular, by continuity of $G$ at $x$ and continuity of $F$ at $x'$, we can find some $0<\gamma<\alpha$ such that
	\begin{equation*}
	\frac{	 G\bbra{x',F(x')\pm\alpha}- G\bbra{x',F(x')\pm\gamma}}{\alpha-\gamma}<-1
	\end{equation*}
	and, moreover, find an open set $V\subset U$ such that $x'\in V$ and such that for every $y'\in V$ we have
	$$F(y')\in\bbra{F(x')-\gamma,F(x')+\gamma}$$ and
	\begin{equation}\label{eq:alphaBeta}
	\frac{	 G\bbra{y',F(y')\pm\alpha}- G\bbra{y',F(y')\pm\gamma}}{\alpha-\gamma}<-1.
	\end{equation}
Using \eqref{eq:alphaBeta} and local convexity of $G$ we obtain
\begin{equation}\label{eq:directionsPlus}
	\sgn\bbra{y_d-F(y')}D_{ \vect{e}_d}  G(y',y_d)<-1\
\end{equation} for every $ y'\in V$ and $y_d\in \bbra{F(y')-\gamma,F(y')+\gamma}\setminus\{F(y')\}$.

\bigskip
In order to construct a function exhibiting this local behaviour within a cylindrical neighbourhood of $x$ (so that Lemma \ref{L:edgeToDC} is applicable), let us define \mbox{$\eta:U\times\R\to\R$} by $$\eta(y)=\eta(y',y_d)\coloneqq-\abs{y_d-F(x')}+ G\bbra{x',F(x')}.$$ 
Then $\eta$ is locally convex on $U\times\bra{\R\setminus F(x')}$, $\eta\bbra{x',F(x')}= G\bbra{x',F(x')}$ and  
\begin{equation}\label{L:eta_derivative}
    \sgn\bra{y_d-F(x')}D_{\vect{e}_d}\eta\bbra{y',y_d}=-1
\end{equation}
for every $y'\in U$ and  $y_d\in\R\setminus \{F(x')\}.$
Using \eqref{eq:directionsPlus} for $y'=x'$, continuity of $G$ at \mbox{$x=\bbra{x',F(x')\pm\gamma}$} and continuity of $F$ at $x'$ imply that there exist some $\eps>0$ and an open convex set \mbox{$x'\in W\subseteq Y$} satisfying the following conditions for every $w'\in W$:
	\begin{itemize}
		\item $\eta\bbra{w',F(x')\pm\gamma}-\eps>  G\bbra{w',F(x')\pm\gamma}$,
		\item $\eta\bbra{w',F(w')}-\eps< G\bbra{w',F(w')}$.
	\end{itemize}
	Then the function $H:W\times\R\to\R$ defined by
	$$
	H(y)=
	\begin{cases}
	\max\bbra{ G(y),\eta(y)-\eps},&\quad y\in W\times \bbra{F(x')-\gamma,F(x')+\gamma},\\
	\eta(y)-\eps,&\quad\text{otherwise}
	\end{cases}
	$$
	satisfies the following: it is continuous, locally convex on $(W\times\R)\setminus\graph F|_W$ and we have  $$\sgn\bbra{y_d-F(y')}D_{\vect{e}_d}H(y)\leq -1\quad\text{whenever~}y\in \bra{W\times \R}\setminus \graph F|_W.$$
	By Lemma~\ref{L:edgeToDC} we obtain that $F$ is DC on $W$ which is a contradiction with the assumptions of the lemma. Hence $G$ is convex on the segment $L$ and the proof is finished.
\end{proof}

\begin{proposition}\label{P:sufficientContidionPR}

	Let $M\subset\R^d$ be a closed set, let $G:\R^d\to\R$ be a continuous function satisfying the following three properties:
	\begin{enumerate}[label={ (\alph*)}]
		\item\label{cond:separatelyConvex} there are $d$ linearly independent directions $v_1,\dots,v_d$ such that $G$ is convex on every line parallel to some $v_n$,
		\item\label{cond:locallyConvex} $G$ is locally convex on $\R^d\setminus M$,
		\item\label{cond:denseSetOfLines} there is a dense set of lines $\LL$ such that $M\cap L$ is countable for every $L\in\LL$.
	\end{enumerate}
Then $G$ is convex on $\R^d$.
\end{proposition}

\begin{proof}
	This is essentially the last part of the proof of \cite[Theorem~1]{MR3178292}. It is clearly enough (by \ref{cond:denseSetOfLines}) to prove that $G$ is convex on $ L $ for every $L\in \LL$. To do that pick some $L=\{A+tv\setsep t\in\R\}\in \LL$. Then $K\coloneqq M\cap L$ is a closed set.
    We may also suppose that $v_n=\vect{e}_n$, $n=1,\dots,d$ and therefore that $G$ is separately convex.
		
	We will first prove the following claim: let $H$ be a closed set such that $G$ is locally convex on $L\setminus H$, then for every isolated point of $H$ there is some $\eps>0$ such that $G$ is convex on $U(a,\eps)\cap L$.
	
	To prove the claim assume that $a$ is an isolated point of $H$, then (by \ref{cond:locallyConvex}) there is some $\eps>0$ such that $U(a,\eps)\cap H=\{a\}$, in which case $G$ is locally convex on $(L\cap U(a,\eps))\setminus\{a\}$.
	Since $G$ is continuous we obtain that $G$ is convex on both $[a,a+\eps v)$ and $[a,a-\eps v)$. This, in particular, implies that both $D^+_{v}f(a)$ and $D^+_{-v}f(a)$ exist.
	By Proposition~\ref{prop:corners} and \ref{cond:separatelyConvex} we know that $D_{v}f(a)\geq -D_{-v}f(a)$ and so $G$ is convex on $[a,a+\eps v)\cup [a,a-\eps v) = U(a,\eps)\cap L$ which proves the claim.
	
	Let $\KK$ be the system of all closed sets $H\subset L$ such that $G$ is locally convex on $L\setminus H$. We know that $K\in \KK$ and, moreover, that
    \begin{itemize}
        \item if $K\in \KK$ then $K'$ (the derivative of $K$) also belongs to $\KK$ by the claim above,
        \item if $\KK^*\subset\KK$ then $\bigcap \KK^*\in \KK$ (directly from the definition of $\KK$)
    \end{itemize}
    therefore $K^{(\alpha)}$ - the $\alpha$-th Cantor-Bendixson derivative of $K$ - also belongs to $\KK$ for every ordinal $\alpha$. As $K$ is closed and countable, there is some (countable) ordinal $\alpha$ such that $K^{(\alpha)}=\varnothing$. Therefore $\varnothing\in\KK$ and $G$ is (locally) convex on $L$.
\end{proof}

\begin{lemma}\label{L:countableIntersection}
	Let $f:\R\to \R$ be a Lipschitz function. Then for every $a\in\R$ the set \mbox{$\{x\setsep f(x)=ax+b\}$} is countable for almost every $b\in\R$.
	In particular, a dense set of lines in $\R^2$ intersect $\graph f$ at countably many points.
\end{lemma}

\begin{proof}
	Pick $a\in\R$.
	Since $f$ is Lipschitz the function $g:x\mapsto f(x)-ax$ is Lipschitz as well and so in particular of bounded variation on every interval $[c,d]$.
	By the Banach indicatrix theorem we have
	\begin{equation*}
	\infty>V_c^d(g)=\int_\R \sharp (g|_{[c,d]})^{-1}(b)\dd b
	\end{equation*}
	This implies that $(g|_{[c,d]})^{-1}(b)$ is finite for almost every $b$ and therefore $g^{-1}(b)$ is countable for almost every $b$, which is what we need.
	
	The second part of the Lemma follows directly from the first part.
\end{proof}

%

\subsection{Proof of Theorem~\ref{T:Function}}
\begin{proof}
	Denote $M\coloneqq \graph f$.
	First assume that $f|_V$ is DC for some open convex set $V\subset U$.
    Making $V$ smaller if needed we can assume that $f=g-h$ on $V$, where $g$ and $h$ are $L$-Lipschitz and convex for some $L>1$.
	Pick $w=(w',w_d)\in (V\times\R)\cap M$ and define $\xi:\R^d\to\R$ by $$\xi(x)=10L\abs{x-w}.$$
	Next, define $\phi:V\times\R\to\R$ by $$\phi(x',x_d)=-\abs{g(x')-h(x')-x_d}+g(x')+h(x')-g(w')-h(w').$$
	It follows directly from its definition that $\phi$ is $5L$-Lipschitz, $\phi(w)=\xi(w)$ and that $\phi<\xi$ on $(V\times\R)\setminus\{w\}$.
	Using continuity of $\phi$ and $\xi$ we obtain $\eps>0$ such that $$\{x\in V\times\R^{d-1}\setsep \phi(x)\leq\xi(x)-\eps \}$$ is a closed subset of $V\times\R$.
	Then the function $G:\R^d\to\R$ defined by
	$$G(x)=\begin{cases}
 \max(\phi(x),\xi(x)-\eps)&\quad \text{for~} x\in V\times \R^{d-1},
 \\ G(x)=\phi(x) &\quad \text{otherwise}
 \end{cases}$$ is well defined, locally convex on $\R^d\setminus M$ (by Lemma~\ref{L:extension} and the fact that the maximum of two convex functions is again a convex function), and non-convex since $G(x)=\phi(x)$ on some neighbourhood of $w$ and $\phi$ is not convex on any convex neighbourhood of $w$ by its definition.
	
	To prove the reverse implication suppose that $f|_V$ is not DC for any open convex set $V\subset U$.
	Let $G: \R^d\to\R$ be a continuous function which is locally convex on $\R^d\setminus M$.
	
	First note that $G$ is convex on every line $L$ parallel to $\vect{e}_d$.
	To see this first observe that there are two principal cases, either $L\cap M=\emptyset$ or $L\cap M\not=\emptyset$.
	In the first case we simply use the local convexity of $G$ on the complement of $M$.
	If $L\cap M\not=\emptyset$ and $G$ is not convex on $L$ then there is another line $L'$ parallel to $L$ such that $L'\cap \graph f|_U\not=\emptyset$ and $G$ is not convex on $L'$ either.
	But this is not possible due to Lemma~\ref{L:convexOnVerticalLines}.

	Moreover, due to the Lipschitzness of $f$ there is an open cone $C$ containing $\vect{e}_d$ with the property that for any $v\in C$ there is an open set $V\subset v^\bot$ and a Lipschitz function $f_v:\overline V\to (v^\bot)^\bot$ such that $M=\{t+f_v(t)\setsep t\in v^\bot\}$.
	By Lemma~\ref{L:twoDCgraphs} $f_v$ is not DC on any open convex subset of $V$ and so by the same reason as above we obtain that $G$ is convex on every line parallel to $v$.
	
	Since $C$ is open there are $d$ linearly independent vectors
	$v_1,\dots, v_d\in C$.
	Applying a suitable affine mapping we may assume that $v_i=e_i$, $i=1,\dots,d$.
	By Proposition~\ref{P:sufficientContidionPR} we only need to prove that there is a dense set of lines intersecting $M$ in countably many points, but this follows directly from Lemma~\ref{L:countableIntersection}.
\end{proof}

\begin{cor}
	There is a Lipschitz function $f:\R\to\R$ such that $\graph f\subset\R^2$ is a $c$-removable set.
\end{cor}

\begin{proof}
	Let $g:\R\to\R$ be a bounded nowhere differentiable continuous function and let $f$ be a primitive function to $g$. Then $f$ is Lipschitz on $\R$. Since $g$ does not have a locally bounded variation (given $g$ is nowhere differentiable), $f$ is not DC on any interval and so $\graph f$ is $c$-removable by Theorem~\ref{T:Function}.
\end{proof}

%

%% file: products.tex

In this section, we aim to prove Theorem~\ref{T:Product}. The main ingredient for implication $\eqref{cond:measure0}\implies\eqref{cond:product_removable}$ is contained in Lemma~5.1 of~\cite{MR3178292}. Here, we introduce a construction which is simpler but essentially equivalent with the one from \cite{MR3178292} in two dimensions and which generalizes to arbitrary dimension (Lemma~\ref{Rn}). Lemma~\ref{mollifying} then resolves a technical aspect of the opposite implication.

\begin{lemma}\label{Rn}
	For each $d\in\N$, $d\geq2$, there exist positive constants $\alpha=\alpha(d)$ and $L=L(d)$ with the following property. Let us take a (necessarily countable) system $\mathcal{I}$ of pairwise disjoint nonempty open intervals contained in $[-1,1]\setminus\{0\}$ of total length $\sum_{I\in\mathcal{I}}\abs{I}< L$. Denote $ U\eqdef\bigcup\mathcal{I}$, $\displaystyle K\eqdef [-1,1]\setminus U$ and for $y\in\R$ define
	\begin{equation}\label{def_Q}
	Q(y)\eqdef 4\int_0^y\int_0^t\bigchi_{\R\setminus K}(s)\dd s\dd t
	\end{equation} using the one-dimensional integration convention $\int_a^b\eqdef -\int_b^a$ if $a>b$. Then the function $F:\R^d\to\R$ given by
	\begin{equation}\label{def_F}
	F(x_1,\dots,x_d)\eqdef \sum_{j=1}^d\frac{\alpha}{2}x_j^2+Q(x_j)-x_jx_{j+1},
	\end{equation} where we set $x_{d+1}\eqdef x_1$ and keep this convention for the sequel, is locally Lipschitz and satisfies the following two conditions:
	\begin{enumerate}[label={\normalfont{\textbf{\alph*)}}}]
		\item\label{loc} $F$ is locally convex on $\R^d\setminus K^d$,
		\item \label{nonconvex} $F$ is not convex on $\R^d$ as we have $$\frac{F(-1,\dots,-1)+F(1,\dots,1)}{2}<F(0,\dots,0).$$
	\end{enumerate}
\end{lemma}
\begin{proof} As intervals from $\mathcal{I}$ are pairwise disjoint, we have $\abs{\bigchi_{\R\setminus K}}\leq 1$ and thus $Q\in\mathcal{C}^1(\R)$. It shows that $F$ is a well defined locally Lipschitz function on $\R^d$. Moreover, the second derivative $Q''$ is continuous (even constant) on $U\cup(-\infty,-1)\cup (1,\infty)$.
	
	For the assertion \ref{loc} let us consider a point $x=(x_1,\dots,x_d)\in\R^d\setminus K^d$. Due to the definition of $K$ there is at least one index $l=l(x)\in \{1,\dots,d\}$ such that $x_l\in J$ for some $J\in\mathcal{I}$, $J=(-\infty,-1)$, or $J=(1,\infty)$ and without loss of generality we can assume that $l=1$. Let us observe that it is now enough to prove that the function
	\begin{equation*}
	G(x_1,\dots,x_d)\eqdef Q(x_1)+\sum_{j=1}^d\frac{\alpha}{2}x_j^2-x_jx_{j+1}
	\end{equation*}
	is locally convex at $x$. Indeed, since $Q$ is clearly a convex function (of one real variable), the difference $F-G$ is convex as well. Since $G$ is of class $\mathcal{C}^2$ on an open neighbourhood of $x$ provided $x_1\in J$, it is enough to prove that the Hessian matrix $H_G\eqdef H_{G}(x)$ is positive definite. An easy computation shows that
	\begingroup
	\renewcommand*{\arraystretch}{1.5}
	$$H_G\eqdef \begin{pmatrix}
	4+\alpha & -1 & 0 & \cdots &-1 \\
	-1 & \alpha & -1 & \cdots & 0 \\
	0 & -1 & \alpha & -1 & \vdots \\
	\vdots & \vdots & -1 &\ddots &  -1 \\
	-1 & 0 & \cdots & -1& \alpha
	\end{pmatrix}.$$
	\endgroup
	The inequality
	\begin{equation*}
	\vect{v}^TH_G\vect{v}>0
	\end{equation*} which we are about to prove for all nonzero test vectors $\vect{v}=(v_1,\dots,v_d)^T\in\R^d$ reads in components as
	\begin{equation}\label{inequality_components}
	4v_1^2+\alpha\sum_{i=1}^d v_i^2-2\sum_{i=1}^d v_iv_{i+1}>0
	\end{equation}  Let us consider the following recurrence relation
	for a fixed $A>0$:
	\begin{align}
	\begin{split}\label{recurrence}
	a_1&=2,
	\\a_{i+1}&=A-\frac{1}{a_i}   \text{~for~}i\in\{1,\dots,d-1\}.
	\end{split}
	\end{align}
	Suppose for the moment that the numbers $a_1,\dots,a_d$ defined by \eqref{recurrence} are all positive. Then we compute
  \begin{equation}\label{clever}	
    \begin{split} 
      0\leq\sum_{i=1}^d\left(\sqrt{a_i}v_i- \frac{1}{\sqrt{a_i}}v_{i+1}\right)^2 &=\sum_{i=1}^d\left(\frac{1}{a_i}+ a_{i+1}\right)v_{i+1}^2 -2\sum_{i=1}^dv_iv_{i+1}\\
      &=\left(2+\frac{1}{a_d}\right)v_1^2+ A\sum_{i=1}^d v_{i}^2 -2\sum_{i=1}^dv_iv_{i+1}.
	\end{split}
  \end{equation}
  Hence for proving that the right-hand side of \eqref{inequality_components} is positive it is enough to find a positive $A$ such that $A<\alpha$ and $2+\frac{1}{a_d}\leq 4$. Fortunately, we are actually able to solve the recurrence relation explicitly for $A=2$. Indeed, one can easily check that the solution of  \eqref{recurrence} for  $A=2$ is given by $$a_i=1+\frac{1}{i}$$ for all $i\in\{1,\dots,d\}$ (independently of the dimension $d\in\N$, $d\geq 2$). In that case it also holds $$2+\frac{1}{a_d}=2+\frac{1}{1+\frac{1}{n}}=2+\frac{n}{n+1}<3<4.$$ Moreover, we observe that $\vect{a}_d\eqdef \big(a_1(A),a_2(A),\dots,a_d(A)\big)$ defined as function taking $A$ and returning the solution of recurrence relation \eqref{recurrence} is well defined on an open neighbourhood of $2$ and continuous at $A=2$. It follows that for a given $d\in\N$, $d\geq 2$, there exists some $A'_d<2$ such that for all $A\in(A'_d,2)$ we have
	$a_i(A)>0$, $i\in\{1,\dots,d\}$, and $2+\frac{1}{a_d(A)}\leq 4$. Hence $H_G$ is positive definite in $[-1,1]^d\setminus K^d$ for any $\alpha>A'_d$. Fixing such $\alpha=\alpha(d)$ concludes the proof of claim \ref{loc}.
	
	Let us now turn our attention to claim \ref{nonconvex}. Set $\mathcal{I}^+\eqdef \{I\in\mathcal{I}\setsep I=(a,b),a>0\}$, $\mathcal{I}^-\eqdef \{I\in\mathcal{I}\setsep I=(a,b),b<0\}$ and note that $\mathcal{I}^+\cap \mathcal{I}^-=\emptyset$ and $\mathcal{I}^+\cup \mathcal{I}^-=\mathcal{I}$. Finally, denote the midpoint of a nonempty interval $J$ by $m(J)$ and employ Fubini's theorem to compute
	\begin{align*}
	Q(1)&=4\int_0^1\int_0^t\bigchi_{U}(s)\dd s\dd t=4\int_0^1\int_s^1\bigchi_{U}(s)\dd t \dd s=4\int_0^1\bigchi_{U}(s)(1-s) \dd s\\&=4\sum_{J\in\mathcal{I}^+}\int_{J}1-s\dd s=4\sum_{J\in\mathcal{I}^+}\abs{J}\left(1-m(J)\right).
	\end{align*}
 Analogously, we compute $Q(-1)=4\displaystyle\sum_{J\in\mathcal{I}^-}\abs{J}\left(1+m(J)\right)$. Combining these two results yields
	\begin{equation}\label{non_convex_vypocet}
	\frac{F(-1,\dots,-1)+F(1,\dots,1)}{2}=\frac{d}{2}\left(\alpha-2+4\sum_{J\in\mathcal{I}}\abs{J}\left(1-\abs{m(J)}\right)\right)<0=F(0,\dots,0)
	\end{equation} provided $4\sum_{J\in\mathcal{I}}\abs{J}<2-\alpha$ since we have  $1-\abs{m(J)}<1$. Hence taking any $0<L<\frac{2-\alpha}{4}$ ensures that $F$ is not convex which concludes the proof of claim \ref{nonconvex} and we are done.
\end{proof}



\begin{lemma}\label{mollifying}
Let $f:\R^d\to\R$ be separately convex. Then it is locally Lipschitz, $\nabla f$ exists a.\,e. on $\R^d$ and $L_{\Omega}(f):=\Lip{\bra{f\vert_\Omega}}<\infty$ for any bounded set $\Omega\subset\R^d$.
Fix a smooth non-negative function 
\begin{equation*}
    \eta\in C^{\infty}_{c}\Bbra{(-1,1)^d}\quad\text{such that}\quad \int_{\R^d}\eta=1
\end{equation*} and for any $\delta,\varepsilon\in(0,1)$ set
\begin{equation}\label{convolution_formula}
f_{\delta,\varepsilon}(x)\eqdef\int_{(-1,1)^{d}}f\bbra{x'-\delta y',x_d-\varepsilon y_d} \eta\bbra{y',y_d} \dd y=\Bbra{f*\eta_{\delta,\varepsilon}}(x)
\end{equation} for 
\begin{equation}\label{kernel_formula}
\eta_{\delta,\varepsilon}(y',y_d)\eqdef\frac{1}{\varepsilon\delta^{d-1}}\eta\bra{\frac{y'}{\delta},\frac{y_d}{\varepsilon}}\quad\text{satisfying}\quad\int_{\R^d}\eta_{\delta,\varepsilon}=1\quad\text{for all~}\delta,\varepsilon>0.
\end{equation}  	Then 
\begin{enumerate}[label=(\roman*)]
\item\label{smoothness} $f_{\delta,\varepsilon}\in C^{\infty}\bbra{\R^d}$ is separately convex and hence $\partial_{ii} f_{\delta,\varepsilon}\geq 0$ on $\R^d$ for $i\in\{1,\dots,d\}$,
\item \label{convergence} $\displaystyle\lim\limits_{\delta,\varepsilon\to 0+} f_{\delta,\varepsilon}= f$ and the convergence is locally uniform on $\R^d$,
\item\label{mixed_derivatives} $\sup_{K}\babs{\partial_{ij} f_{\delta,\varepsilon}}\leq C(K,f,\eta,\delta)$ for any compact set $K\subset\R^d$ and all $i,j\in \{1,\dots,d\}$ such that $(i,j)\neq (d,d)$.

\end{enumerate}
\end{lemma}
\begin{proof}
Parts \ref{smoothness} and \ref{convergence} hold since \eqref{convolution_formula} and \eqref{kernel_formula} show that $f_{\delta,\varepsilon}$ is a convolution of a separately convex function with a smooth compactly supported and non-negative kernel. 

For part \ref{mixed_derivatives} assume that $i<d$ and employ \eqref{convolution_formula} and \eqref{kernel_formula} once again to obtain
\begin{align*}
\babs{\partial_{ij} f_{\delta,\varepsilon}(x)}&=\babs{\partial_{ij} \bra{f*\eta_{\delta,\varepsilon}}(x)}=\babs{\bra{\partial_j f*\partial_i\eta_{\delta,\varepsilon}}(x)} 
\leq\sup_{U(x,\delta)}\abs{\nabla f}\bra{\frac{1}{\varepsilon\delta^{d}}\int_{\R^d}\abs{\partial_i\eta\bra{\frac{y'}{\delta},\frac{y_d}{\varepsilon}}}\dd y}\\ &\leq\sup_{U(x,\delta)}\abs{\nabla f}\frac{1}{\delta}\int_{\R^d}\abs{\nabla\eta}\leq  \frac{C(\eta)L_{K^{\delta}}(f)}{\delta}
\end{align*} for any $x\in K$, where the last inequality follows from a simple change of variables. If $i=d$, then after swapping the partial derivatives the same argument works as $(i,j)\neq (d,d)$.
\end{proof}

\subsection{Proof of Theorem \ref{T:Product}}

\begin{proof} 
Let us denote the considered product by $$P=A_1\times\cdots\times A_d.$$

We will start with the implication $\eqref{cond:product_removable}\implies\eqref{cond:measure0}$, proving it indirectly.

If $\eqref{cond:measure0}$ does not hold, then either at least $d-1$ of the sets $A_i$ are not nowhere dense, or $P$ has a positive Lebesgue measure.

 First, if at least $d-1$ of the sets $A_i$ are not nowhere dense, then since all of them are nonempty and closed, $P$ contains a portion of a flat hypersurface which is not $c$-removable (for example by Theorem~\ref{T:Function}).

\medskip
Second, if $P$ has a positive Lebesgue measure then $\abs{A_i}>0$ for all $i\in\{1,\dots,d\}$. We will proceed analogously as in the proof of Theorem 2 in \cite{MR3178292} to prove that $P$ is not $c$-removable. It follows from Lebesgue's density theorem that there exists $a_i\in A_i$ which is a point of density of $A_i$ for every $i\in\{1,\dots,d\}$. As (non-)convexity of a function is not affected by an affine transformation of coordinates, we can also assume that $a_i=0$ for all $i\in\{1,\dots,d\}$. Then we observe that $0$ is a point of density of the set $M\eqdef \bigcap_{i=1}^d\left(A_i\cap-A_i\right)$ which clearly satisfies $M^d\subset A_1\times\cdots\times A_d$. It follows from the density of $M$ at $0$ that there is $r>0$, $r\in M$ such that for all $i\in\{1,\dots,d\}$ we have $$\frac{\abs{(-r,r)\cap M}}{2r}>1-L(d)$$ where $L(d)$ is given by Lemma \ref{Rn} and $\{r,-r\}\subset M$ as $M$ is closed and symmetric. Again by the affine transformation argument we can assume that $r=1$. Denote $G=[-1,1]\setminus M$, then $G\subset (-1,1)$ such that $\abs{G}<L(d)$. Since $G$ is a sequence of pairwise disjoint nonempty open intervals which do not contain zero we can employ Lemma \ref{Rn} to obtain a function $F:\R^d\to\R$ showing that $M^d$ (and consequently $P$) is not c-removable.

This concludes the proof of implication $\eqref{cond:product_removable}\implies\eqref{cond:measure0}$. Now we prove the opposite implication.

\medskip
Assuming that at least two of the sets $A_i$ are nowhere dense in $\R$ and $|P|=0$ we will prove that $P$ is $c$-removable as follows. 
First note that if $|P|$=0 then there is $j\in\{1,\dots,d\}$ such that $|A_j|=0$ - without loss of generality we assume that $\abs{A_d}=0$.
Let $f:\R^d\to\R$ be everywhere continuous and locally convex on $
\R^d\setminus P$. Pick any $j\in\{1,\dots,d\}$. Since at least two of the sets $A_i$ are nowhere dense, the orthogonal projection of $P$ along direction $\vect{e}_j$ -- which is isometric to the $(d-1)$-fold product $$A_1\times\cdots\times A_{j-1}\times A_{j+1}\times \cdots\times A_d$$ of all the sets except for $A_j$ -- is nowhere dense as well and hence there is a dense set of lines parallel to $\vect{e}_j$ avoiding $P$. Since $j$ was arbitrary, it follows that $f$ is separately convex. By Lemma \ref{mollifying}, $f_{\delta,\varepsilon}$ is separately convex as well and moreover locally convex on $$\R^{d-1}\times\bra{ \R\setminus \overline{ (A_d)^{\varepsilon}}}$$ for any $\delta,\varepsilon\in (0,1)$ which follows easily from \eqref{convolution_formula} and \eqref{kernel_formula}. Now assume for contradiction that $f$ is not convex on $\R^d$. Using part \ref{convergence} of Lemma \ref{mollifying}, we find and fix some $\alpha,\delta>0$ such that 
\begin{equation}\label{g_def}
g_{\varepsilon}\bra{x}=f_{\delta,\varepsilon}\bra{x}+\frac{\alpha}{2}\abs{x}^2
\end{equation} is not convex either for any $0<\varepsilon<\delta$. Up to a translation, we can thus assume there is a line \mbox{$L=\{t\vect{v}:t\in \R\}$} for some $\vect{v}\in S^{d-1}$ and numbers $t_1<t_2$ such that 
\begin{equation}\label{inequality_for_contradiction}
\vect{v}\cdot\nabla g_{\varepsilon}\bra{t_1\vect v}>\vect{v}\cdot\nabla g_{\varepsilon}\bra{t_2\vect v}.
\end{equation} whenever $0<\varepsilon<\delta$. Let us write $\vect{v}=(v_1,\dots,v_d)$ and note that since $g_{\varepsilon}$ is separately convex, the components $v_i$ cannot be zero. Up to a reflection we can further assume $v_d>0$.

Let us fix a cube $C\eqdef I^d$ for some open interval $I\subset\R$ large enough so that $C$ contains $U(t_1\vect v,1)$ and $U(t_2\vect v,1)$. Since $A_d\cap \overline{I}$ is compact and of zero measure, we have
\begin{equation}\label{measure_continuity}
\lim_{\gamma\to 0+}\Babs{(A_d)^{\gamma}\cap \overline{I}}=\BBabs{\bigcap_{n=1}^{\infty} (A_d)^{\frac1n}\cap \overline{I}}=\Babs{\overline{A_d}\cap\overline{I}}=\babs{A_d\cap\overline{I}}=0.
\end{equation}

Set $T_{\varepsilon}:=\bigl\{t\in(t_1,t_2):tv_2\in (A_d)^{\varepsilon}\bigr\}$ and note that since $g_{\varepsilon}=f_{\delta,\varepsilon}+\frac{\alpha}{2}\abs{x}^2$ is smooth and locally convex in $\R\times\bra{ \R\setminus \overline{ (A_d)^{\varepsilon}}}$, the matrix $$\nabla^2g_{\varepsilon}(t\vect{v})=\nabla^2f_{\delta,\varepsilon}(t\vect{v})+ \alpha\mathrm{Id}$$ is positive semi-definite for any $t\notin T_{\varepsilon}$. Let us write
\begin{align}
\begin{split}\label{inequality_final}
\vect{v}\cdot\nabla g_{\varepsilon}\bra{t_2\vect v}-\vect{v}\cdot\nabla g_{\varepsilon}\bra{t_1\vect v}&=\int_{t_1}^{t_2} \vect{v}\cdot\nabla^2g_{\varepsilon}(t\vect{v})\vect{v} \dd t\\&\geq \int_{(t_1,t_2)\setminus T_{\varepsilon}}\alpha \dd t-2\sum_{1\leq i<j\leq d}\int_{T_{\varepsilon}}\babs{v_i\partial_{ij}g_{\varepsilon}(t\vect{v})v_j} \dd t\\&\geq\alpha(t_2-t_1-\babs{T_{\varepsilon}})-2\babs{T_{\varepsilon}}C\bra{\eta,S,f,\delta,d}
\end{split}
\end{align} where we used parts \ref{smoothness} and \ref{mixed_derivatives} of Lemma \ref{mollifying}. Since $$\babs{T_{\varepsilon}}=\frac{1}{v_d}\babs{(A_d)^{\varepsilon}\cap [t_1v_d,t_2v_d]}\leq\frac{1}{v_d}\Babs{(A_d)^{\varepsilon}\cap \overline{I}},$$ it follows from \eqref{measure_continuity} that we can take $\varepsilon\in (0,\delta)$ small enough so that the last quantity in \eqref{inequality_final} is positive which contradicts \eqref{inequality_for_contradiction}.
\end{proof}

%% file: curve.tex
In this section, we aim to prove Theorem~\ref{T:Curve}.

\subsection{Preliminary definitions and lemmas}\label{Prelim:curve}

  For any numbers $\delta, \eps\neq 0$ we define the linear transformations $L_\delta^\eps, R_\delta^\eps\colon \R^2\to \R^2$ and translation $T_{(x_0,y_0)}\colon \R^2\to \R^2$  for $(x,y)\in\R^2$ as follows:
  \[L_\delta^\eps(x,y)=(\delta x, \eps y),\quad R_\delta^\eps(x,y)=\Big(\frac{x}{\delta}, \frac{y}{\eps}\Big)\quad\mbox{ and }\quad T_{(x_0,y_0)}(x,y)=(x-x_0,y-y_0).\]

\begin{figure}
  \centering
  \includegraphics{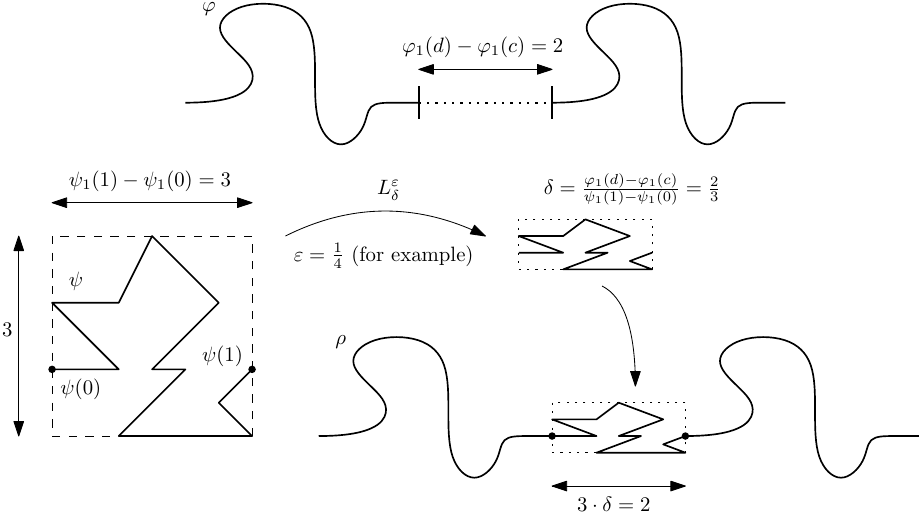}
  \caption{replacing a piece of $\varphi$ by a rescaled $\psi$}\label{F:CurveConstr}
  \end{figure}

  Let $\varphi, \psi \colon [0,1]\to\R^2$ be continuous 1-to-1 curves,
  $\varphi=(\varphi_1,\varphi_2)$, $\psi=(\psi_1, \psi_2)$, and $c,d\in[0,1]$ be such that $c<d$ and
  \begin{equation}\label{E:znaceni1}
  \varphi_2(c)=\varphi_2(d), \quad\text{ and }\quad \psi_2(0)=\psi_2(1).
  \end{equation}
  Then for any $\eps>0$ we denote by
  \[\varphi \spoj{c}{d}{\eps} \psi \]
  the curve $\rho\colon [0,1]\to\R^2$ defined by the following formula wherein $\delta=\frac{\varphi_1(d)-\varphi_1(c)}{\psi_1(1) - \psi_1(0)}$; see Figure~\ref{F:CurveConstr}:
  \[\rho(t)= \begin{cases}
               \varphi(c)+ L_\delta^\eps \Big( \psi\big( \frac{t-c}{d-c}\big) - \psi(0)\Big), & \mbox{if } t\in[c,d]; \\
               \varphi(t), & \mbox{otherwise}. \\
             \end{cases}\]
  One can readily check that \eqref{E:znaceni1} implies that $\big(\varphi\spoj{c}{d}{\eps} \psi\big) (c) = \rho(c) = \varphi(c)$ and $\big(\varphi\spoj{c}{d}{\eps} \psi\big) (d) = \rho(d) = \varphi(d)$, hence $\rho$ is a continuous curve.

  We denote by $\omega$ the set of all natural numbers, including $0$. In the recursive construction below we will index our objects by finite sequences of elements of $\{0,1,2,3\}$. For $n\in\omega$, we denote $\Sigma_4^n = \{0,1,2,3\}^n$, $\IND = \bigcup_{n=0}^\infty \Sigma_4^n$ (note that $\Sigma_4^0=\{\emptyset\}$) and $\Sigma_4=\{0,1,2,3\}^\omega$ (infinite sequences indexed by elements of $\omega$). We may (and often will) consider a sequence $s\in\Sigma_4^n$ as a mapping $s\colon\{0,1,2,\ldots,n-1\}\to\{0,1,2,3\}$, and will also use the notation $s=(s(0),s(1),\dots, s(n-1))$ (except for the empty sequence $\emptyset$, the only element of $\Sigma_4^0$). For example, $\Sigma_4^1=\{(0),(1),(2),(3)\}$, $(0,0,1,3,1)\in \Sigma_4^5$, etc. Similarly, elements of $\Sigma_4$ are mappings $\omega\to\{0,1,2,3\}$.

  If $s\in \IND$ (i.e. $s$ is a finite sequence of elements of $\{0,1,2,3\}$), by $s(i)$ we mean the $i$-th entry of the sequence $s$. We denote by $\abs{s}$ the length of $s$, i.e. the cardinality of its domain. Hence, $s\in \Sigma_4^{\abs{s}}$, and if $s$ is of the form $\bigl(s(0), s(1), \ldots , s(k-1)\bigr)$, then $\abs{s}=k$; therefore $s(i)$ is defined exactly for $i\in\{0,1,\ldots, \abs{s}-1\}$. Naturally, if $s=\emptyset$, we have $\abs{s}=0$.

  Since elements of $\IND$ and $\Sigma_4$ are mappings, they can be restricted to smaller sets. If $s\in\IND$ and $n\in\omega$ are such that $\abs{s}\leq n$, then $s|n$ denotes the restriction of $s$ to $\{0,1,\dots,n-1\}$, i.e. $s$ truncated to first $n$ entries. If $r,s\in\IND$ and  $r=s|n$ for some $n\in\omega$, we say that $r$ is a restriction of $s$ or that $s$ extends (is an extension of) $r$. We use the same notation and terminology also for $s\in \Sigma_4$. For example, we may write $(0,0,1,3,1)|3=(0,0,1)$, or say that $(0,0,1,3,1)$ extends $(0,0,1)$, etc.

  For $s,r\in\IND$ we define $s\conc r=(s(0),s(1),\dots, s(\abs{s}-1),r(0),r(1),\dots, r(\abs{r}-1))$, the concatenation of $s$ and $r$ (in this order). If $r\in\Sigma_4^1$, so $r=(i)$ for some $i\in\{0,1,2,3\}$, we write $s\conc i$ as a shortcut for $s\conc (i)=s\conc r$. For example, $(0,1,0)\conc 3 \eqdef (0,1,0)\conc (3) = (0,1,0,3)$.

  \paragraph{Order on $\IND$:} We will use the natural linear order relation $\prec$ on $\IND$: given any $r,s\in\IND$, $r\prec s$ if and only if $(\abs{r}<\abs{s}) \lor \big(\abs{r}=\abs{s} \land r\leqslant_{\text{LEX}} s \big)$, where $\leqslant_{\text{LEX}}$ is the standard lexicographic order on $\IND$. Obviously the order $(\IND, \prec)$ is isomorphic to the usual order $(\omega, <)$, so we can number the elements of $\IND$ accordingly, obtaining the sequence $s_0, s_1,\ldots$; we then have $s_0=\emptyset$, $s_1=(0), s_2=(1), \ldots, s_5=(0,0), s_6=(0,1)$ etc. Let us denote this order isomorphism $\ord\colon \IND \to \omega$ so that we have $\ord(s_n)=n$ for all $n\in \omega$. We will occasionally abuse the notation by denoting $s-1$ the predecessor (if it exists) of $s$ with respect to $\prec$ (we thus have $s_n-1 = s_{n-1}$). For $\alpha\in\Sigma_4$ (i.e. a sequence $\alpha\colon \omega\to \{0,1,2,3\}$) we denote $\alpha|n = (\alpha(0),\alpha(1),\ldots, \alpha(n-1))$ (i.e. the restriction of $\alpha$ to $n=\{0,1,\ldots n-1\}$), and we use the same notation for restrictions of finite sequences too.

  For technical reasons we define the predecessor of $\emptyset$ as $\emptyset-1\eqdef -1$, and extend $\ord(-1)\eqdef -1$.
  \medskip

  Given a rhombus $E$ with diagonals parallel to coordinate axes, we denote by $E^+$ the closed triangle that is the top half of $E$ and, similarly, $E^-$ means the bottom part of $E$.

%
%

In the proof of Theorem~\ref{T:Curve} we shall rely on the following simple geometrical lemma.

\begin{figure}
\centering
\includegraphics[page=1]{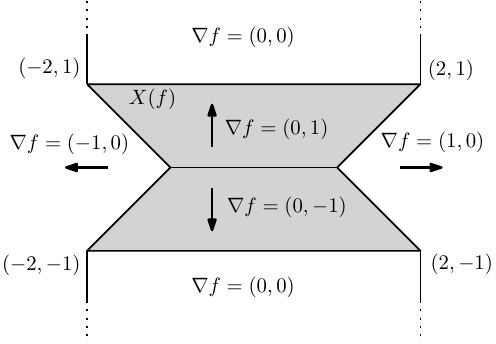}
\caption{function $f$}\label{F:funkcef}
\end{figure}

\begin{lemma}\label{L:funkce}
  Let the function $f\colon \R^2\to \R$ be defined for $(x,y)\in \R^2$ by (see Figure~\ref{F:funkcef})
  \[f(x,y)=\begin{cases}
             \max( \abs{x}-1,\abs{y}), & \mbox{if } \abs{x}< 2, \abs{y}< 1; \\
             \max(\abs{x}-1,1 ), & \mbox{otherwise}.
           \end{cases}\]
  For $\eps>0$ and $\delta>0$, denote $f_\delta^\eps  = f\circ R_\delta^\eps$. Moreover, given any function $g\colon \R^2\to \R$ we denote
  \[X(g)=\Bigl\{(x,y)\in \R^2\setsep \Bigl|\frac{\partial g}{\partial y}(x,y)\Bigr|>0\Bigr\}. \]
  Then the following propositions are true:
  \begin{enumerate}[(i)]
    \item \label{L:Claim1} $X(f_\delta^\eps) = L^\eps_\delta\bigl(X(f)\bigr)$ is open and $\conv \bigl(X(f_\delta^\eps)\bigr) = (-2\delta, 2\delta) \times (-\eps,\eps)$;
    \item \label{L:Claim6} $\frac{\partial f_\delta^\eps}{\partial y}(x,y)=0$ for all points $(x,y)\notin \overline{X(f^\eps_\delta)}$;
    \item \label{L:Claim2} $f_\delta^\eps$ is locally convex on $\R^2\setminus (L_1\cup L_2)$ where
    \[L_1 = [-2\delta,2\delta]\times \{\eps\} \quad\text{ and }\quad L_2 = [-2\delta,2\delta]\times \{-\eps\};\]
    \item \label{L:Claim3}
    $\Lip \bigl(f_\delta^\eps|_{\R^2\setminus (-2\delta,2\delta)\times(-\eps,\eps)}\bigr) = 1/\delta$ and $\Lip \bigl(f_\delta^\eps) = \max (1/\eps,1/\delta)$;
    \item \label{L:Claim4} $f_\delta^\eps$ is affine on $X(f_\delta^\eps)\cap \{(x,y)\setsep y<0\}$ and on $X(f_\delta^\eps)\cap \{(x,y)\setsep y>0\}$;
    \item \label{L:Claim5} if $A\in X(f_\delta^\eps)\cap \{(x,y)\setsep y<0\}$ and $B\in X(f_\delta^\eps)\cap \{(x,y)\setsep y>0\}$, then
        \[\frac{\partial f_\delta^\eps}{\partial y} (A)=-\frac{1}{\eps}\quad\text{ and }\quad \frac{\partial f_\delta^\eps}{\partial y} (B) = \frac{1}{\eps}. \]
  \end{enumerate}
\end{lemma}

\begin{proof}
  Items \ref{L:Claim1}, \ref{L:Claim2}, \ref{L:Claim4} are clear from the picture.   Item \ref{L:Claim5} is clear from the affinity (the derivatives exist).

  The equality $\Lip \bigl(f_\delta^\eps|_{X(f_\delta^\eps)}\bigr) = 1/\eps$ in \ref{L:Claim3} can be seen as follows: the function $f_\delta^\eps|_{X(f_\delta^\eps)}$ can easily be extended to the whole rectangle $R\eqdef \conv(X(f_\delta^\eps))$ in such a way that the function is affine both on $R\cap\{(x,y)\setsep y>0\}$ and on $R\cap\{(x,y)\setsep y<0\}$. It is now defined on a convex set where it clearly still has Lipschitz constant equal to $1/\eps$.

  Regarding the equality $\Lip \bigl(f_\delta^\eps|_{\R^2\setminus X(f_\delta^\eps)}\bigr) = \max(1/\eps,1/\delta)$, one can see that $f_\delta^\eps$ is Lipschitz with constant $1/\delta$ on any convex subset of $\R^2\setminus X(f_\delta^\eps)$. However, for two points $A,B\in\R^2$ such that the line segment $[A,B]$ passes through $X(f_\delta^\eps)$ we could be in trouble; hence the maximum. It is easy to see that worse cases are impossible: slope over the line segment connecting $(\delta,0)$ to $(2\delta,\eps)$ is strictly less than both $1/\eps$ and $1/\delta$; indeed, e.g. the slope $1/\eps$ we obtain over the segment connecting $(\delta,0)$ and $(\delta,\eps)$ which is shorter, and represents the same increment in value of the function.

  To prove $\Lip \bigl(f_\delta^\eps|_{\R^2\setminus (-2\delta,2\delta)\times(-\eps,\eps)}\bigr) = 1/\delta$, simply note that the function
  \[g(x,y)\eqdef\begin{cases}
                  f_\delta^\eps(x,y), & \mbox{if } (x,y)\notin (-2\delta,2\delta)\times(-\eps,\eps) \\
                  1, & \mbox{otherwise}.
                \end{cases}\]
  is continuous and, in fact, Lipschitz with constant $1/\delta$ on $\R^2$.
\end{proof}

We shall use the following classical theorem due to S.~Go\l\k{a}b (see \cite[Theorem~3.18]{Falconer86}):
\begin{specveta*}{Theorem G}\label{T:Golab}
  Let $\{E_n\}$ be a sequence of continua in $\R^d$ convergent in the Hausdorff metric to a compact set $E$. Then $E$ is a continuum and
  \begin{equation*}
    \HH^1(E)\leqslant \liminf_{n\to\infty} \HH^1(E_n).
  \end{equation*}
\end{specveta*}

\subsection{Idea of the proof}\label{R:metodaDk}
  The idea of our proof of Theorem~\ref{T:Curve} is as follows: we start with the function $G\colon \R^2\to \R$ defined by equation \eqref{E:defG} below.
  \begin{figure}[h]
    \centering
    \includegraphics[page=2]{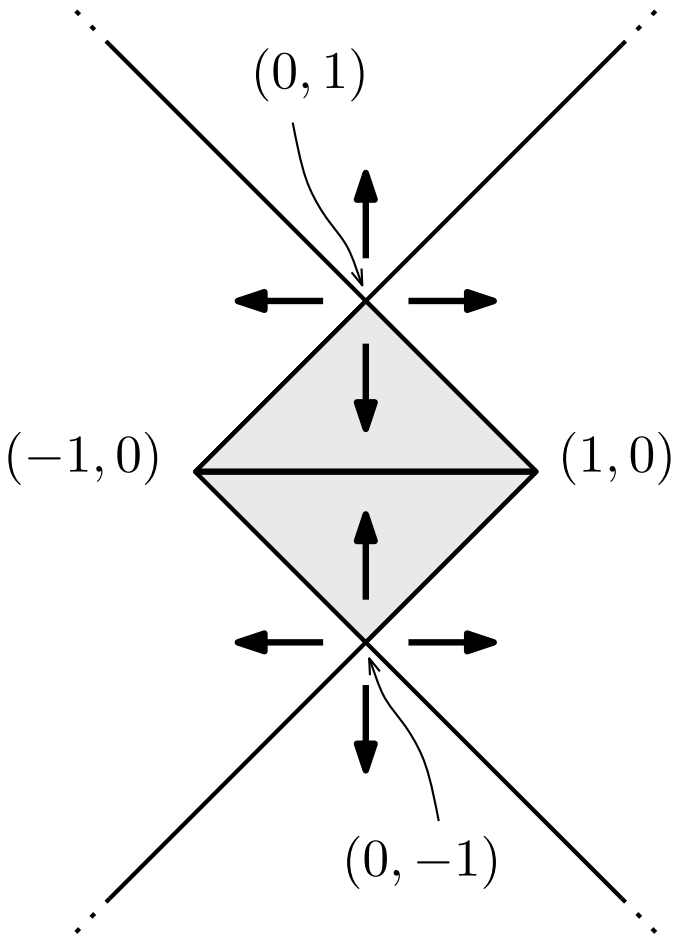}
    \caption{function $G$}\label{F:funkceG}
  \end{figure}
  It is easy to see that $G$ is locally convex in the complement of the ($0$\textsuperscript{th} generation) line segment $L_\emptyset\eqdef [-1,1]\times\{0\}$; note also that $G(0,1)=0$, $G(0,0)=1$ and $G(0,-1)=0$, showing that $G$ is non-convex. This function witnesses the fact that the line segment $L_\emptyset$ is not $c$-removable as $G$ is locally convex in the complement of $L_\emptyset$ and is not convex. Such is the initial state of a recursive construction we shall now perform, following the order on $\IND$ described in Subsection~\ref{Prelim:curve}.

  At step $s=\emptyset$ of the construction, we will remove a small open part from the middle of line segment $L_\emptyset$, obtaining two shorter (closed) ones, and we will ``cover the resulting hole from below and from above'' by two new horizontal segments. We now have four line segments denoted $L_{(0)},L_{(1)},L_{(2)},L_{(3)}$ of the $1$\textsuperscript{st} generation (they are indexed by sequences of length $1$); obviously, their union, say $L$,  is not $c$-removable, but the function $G$ fails to witness this fact because it is not convex in any neighbourhood of any of the points ``removed'' from the middle of $L_\emptyset$ (and such points are elements of the complement of $L$). We can, however, add to $G$ a function $f_\emptyset$ (a modification of $f$ from Lemma~\ref{L:funkce}) to fix this issue, thus obtaining a function $F_\emptyset\eqdef  G+f_\emptyset$; if done carefully, this produces a function witnessing the non-$c$-removability of $L$. Note that at this step of the construction, we have defined $F_\emptyset$ ($0$\textsuperscript{th} generation-object), but we already have line segments $L_{(0)},\ldots, L_{(3)}$ that are of the $1$\textsuperscript{st} generation. This should be made clear also by the following.

  What we did with the original line segment $L_{\emptyset}$ we keep doing to further line segments (following the linear order $\prec$ on our index set $\IND$): At step $s=(0)$ of our construction, $L_{(0)}$ ``is replaced by'' four line segments of $2$\textsuperscript{nd} generation, namely $L_{(0,0)},L_{(0,1)},L_{(0,2)},L_{(0,3)}$, and we define the function $F_{(0)}$ that witnesses the non-$c$-removability of the ``current segments'':
  \[L_{(1)}\cup L_{(2)}\cup L_{(3)}\cup L_{(0,0)}\cup L_{(0,1)}\cup L_{(0,2)}\cup L_{(0,3)} = \bigcup_{(0)\prec r \preccurlyeq (0,3)}L_r.\]

  \begin{figure}
    \centering
    \includegraphics{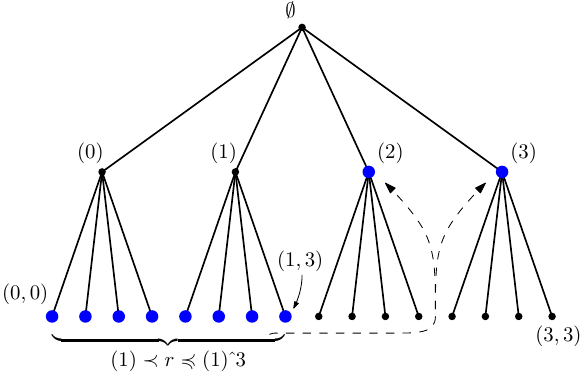}
    \caption{``current indices $r$'' at step $s=(1)$}\label{F:TreeIndices}
  \end{figure}

  At step $s=(1)$ we continue to $L_{(1)}$, replacing it by the next four line segments of the $2$\textsuperscript{nd} generation, and we define a function $F_{(1)}$ that witnesses the non-$c$-removability of the union of the ``updated current segments'', i.e. the set
  \[L_{(2)}\cup L_{(3)}\cup L_{(0,0)}\cup L_{(0,1)}\cup L_{(0,2)}\cup L_{(0,3)}\cup L_{(1,0)}\cup L_{(1,1)}\cup L_{(1,2)}\cup L_{(1,3)} = \bigcup_{(1)\prec r \preccurlyeq (1,3)}L_r.\]
  We proceed similarly for $s=(2), (3), (0,0), (0,1), \dots$ etc. Note that already at step $s=(0,0)$ we define $3$\textsuperscript{th}-generation line segments (namely $L_{(0,0,0)},L_{(0,0,1)},L_{(0,0,2)},L_{(0,0,3)}$), and so on. Of course, at step $s\in\IND$ of our construction, the ``current segments'' are $L_r$ for $s\prec r \preccurlyeq s\conc 3$. It is useful to keep this in mind to better understand the simple, yet relatively technical, proof.

  \begin{figure}
    \centering
    \includegraphics{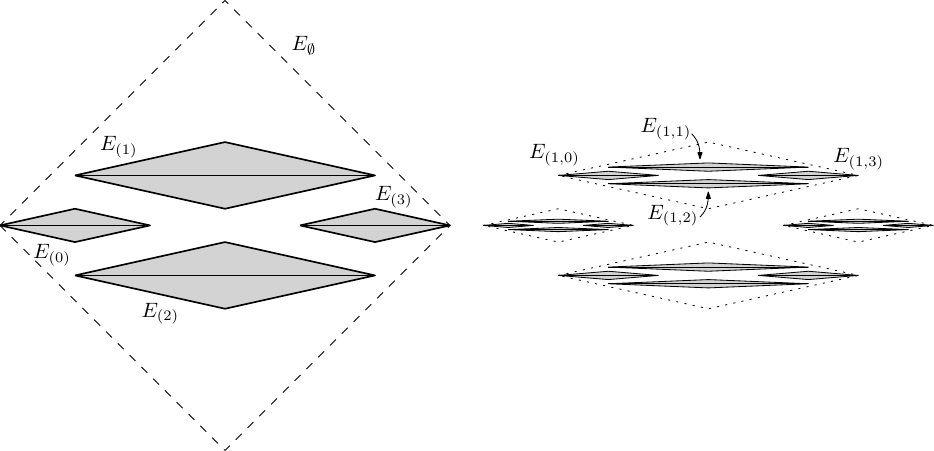}
    \caption{the rhombi $E_s$}\label{F:kosoctverce}
  \end{figure}

  Continuing this process \emph{ad infinitum} in a careful enough way yields a totally disconnected perfect set $C$ (the limit set of all the unions of segments of the same generation) that is non-$c$-removable, as witnessed by the (locally uniform) limit of the functions $F_s$ that we construct along with the line segments. Moreover, in each step of our construction we cover all the ``current segments'' by a continuous curve and make sure that such curves converge to a ``limit curve'' of finite length that covers our set $C$, thus proving our claim that $\HH^1(C)<\infty$.

\subsection{Proof of Theorem~\ref{T:Curve}}

\begin{proof}
  The proof follows the plan outlined in Subsection~\ref{R:metodaDk}. We first define the function (see Figure~\ref{F:funkceG})
  \begin{equation}\label{E:defG}
    G(x,y)\eqdef  \min \bigl( \max(\abs{x},\abs{y-1}), \max(\abs{x},\abs{y+1}) \bigr)
  \end{equation}
  and recall that $G$ is locally convex in the complement of the line segment $[-1,1]\times\{0\}$ (i.e. the segment $L_\emptyset$; see below) and non-convex, as witnessed by the equalities
  \begin{equation}\label{E:GjeNekonv}
     G(0,1)=0, \quad G(0,0)=1 \quad\text{ and }\quad G(0,-1)=0.
  \end{equation}

  We start our construction by letting $F_{-1} \eqdef G$, $L_\emptyset \eqdef [-1,1]\times\{0\}$, $\varphi_{-1}$ be the normalized parametrization of $L_\emptyset$ such that $\varphi_{-1}(0)=(-1,0)$ and $\varphi_{-1}(1)=(1,0)$, and $E_\emptyset$ be the (closed) square with diagonal $L_\emptyset$.

  For $s\in\IND$ we shall recursively define the following objects:
  \begin{itemize}
    \item nontrivial closed horizontal line segments $L_s\subseteq \R^2$,
    \item piece-wise affine functions $F_s\colon \R^2 \to \R$,
    \item closed (full) rhombi $E_s\subseteq \R^2$ with diagonals parallel to coordinate axes, and
    \item continuous 1-to-1 curves $\varphi_s\colon [0,1]\to\R^2$
  \end{itemize}
  satisfying (for all $s\in\IND$) the conditions \ref{C:podm2}--\ref{C:podm14POSLEDNI} below. We have already defined $L_\emptyset$ and $E_\emptyset$; all the other objects (including $F_\emptyset$ and $\varphi_\emptyset$) are defined below.


  Recall that if $s\in\IND$, we denote by $s-1$ the element $r$ of $\IND$ that satisfies $\ord(r)=\ord(s)-1$, i.e. the predecessor of $s$ w.r.t. $\prec$. In particular, $-1=\emptyset -1$ is the formal predecessor of $\emptyset$ with $\ord(-1)=-1$ (as $\ord(\emptyset)=0$).

  \begin{enumerate}[(i)]
    \item \label{C:podm2} If $s\neq\emptyset$, then $L_s$ is the (strictly) longer diagonal of $E_s$;
    \item \label{C:podm3} for all $r\in\IND$ either $E_r\subseteq E_s$ or $E_s\subseteq E_r$ or $E_r\cap E_s = \emptyset$;
    \item \label{C:podm4} for all $r\in\IND$, $E_r\subseteq  E_s$ if and only if $r$ extends $s$ (i.e. there is $t\in\IND$ s.t. $r=s\conc t$);
    \item \label{C:podm5} $\ell(L_{s\conc i}) < \frac{1}{2} \ell(L_s)$, $i\in \{0,1,2,3\}$;
    \item \label{C:podm6} $\|F_s - F_{s-1}\|_{[-1,1]^2}\leqslant 2^{-\ord(s)-3}$; 
    \item \label{C:podm8} $\Lip\big((F_s-F_{s-1})|_{\R^2\setminus (-1,1)^2}\big)\leqslant 2^{-\ord(s)}$;
    \item \label{C:podm7} $F_s$ is locally convex on
       $\displaystyle\R^2 \setminus\Big( \bigcup_{s\prec r\preccurlyeq s\conc 3} L_r \Big);$
    \item \label{C:podm11} for all $s\prec r\preccurlyeq s\conc 3$, $A\in\Int E_r^-$ and $B\in \Int E_r^+$,
    \begin{equation}\label{E:VelikostZlomuPodm}
      \frac{\partial F_s}{\partial y} (A) - \frac{\partial F_s}{\partial y} (B) = 2^{1-\# \{i\setsep r(i)\in\{1,2\}\}};
    \end{equation}
    \item \label{C:podm16} the curve $\varphi_s$ is continuous;
    \item \label{C:podm15} for any interval $[c,d]\subseteq [0,1]$, if $\varphi_s([c,d])$ is a horizontal line segment, then the first component of $\varphi_s|_{[c,d]}$ is increasing;
        in words, $\varphi_s$ goes through all horizontal segments contained in $\langle \varphi_s \rangle$ in left-right direction;
    \item \label{C:podm13} $\|\varphi_s - \varphi_{s-1}\|<2^{-\ord(s)}$, that is $|\varphi_{s}(t)-\varphi_{s-1}(t)| < 2^{-\ord(s)}$ for all $t\in[0,1]$;
    \item \label{C:podm12} $\langle \varphi_s \rangle \cap E_r = L_r$ for all $s\prec r\preccurlyeq s\conc 3$;
    \item \label{C:podm17} the curve $\varphi_s$ is 1-to-1;
    \item \label{C:podm14POSLEDNI} $\ell(\varphi_{s-1})\leqslant \ell(\varphi_s) \leqslant \ell(\varphi_{s-1})+ 2^{-\ord(s)}<\infty$;
  \end{enumerate}

  The recursive definition and the inductive proof of the objects and their properties above will be performed simultaneously in the usual way. Note that since the index set $\IND$ is linearly ordered by $\prec$ into the sequence $\{s_n\}_{n=0}^\infty$, we could equivalently formulate the recursion in terms of natural numbers as  usual. The tree structure of $\IND$ does not affect this; however, it provides a better insight into the construction and the argument. Note also that in step $s\in\IND$ (equivalently, in step number $\ord(s)\in\omega$) we define the function $F_s$, the curve $\varphi_s$ and the sets $L_{s\conc i}, E_{s\conc i}$ ($i\in \{0,1,2,3\}$) (see Subsection~\ref{R:metodaDk}); we use for this the sets $L_s$ and $E_s$, defined in a previous step (specifically in the step $r=s|k$ where $k=\abs{s}-1$, of course, assuming $\abs{s}>0$).

  Let $s\in \IND$ (note that we do not exclude the case $s=\emptyset$) and assume that $F_r, \varphi_r$ have been defined for all $r\prec s$ (the definitions for $r=\emptyset -1 =-1$ are given above), and $L_r, E_r$ have been defined for $r \preccurlyeq (s-1)\conc 3$ (or just for $r=\emptyset$ in the case $s=\emptyset$). Moreover, assume that these objects satisfy all the conditions \ref{C:podm2}--\ref{C:podm14POSLEDNI} with \ref{C:podm2},\ref{C:podm3} and \ref{C:podm4} satisfied up to $(s-1)\conc 3$ (observe that $s\prec (s-1)\conc 3$). We  want to define $L_{s\conc i}, E_{s\conc i}$ ($i\in \{0,1,2,3\}$), $F_s$ and $\varphi_s$.

  To define the segments $L_{s\conc i}$, let $(x,y)=(x_s,y_s)\in L_s$ be the center of $L_s$ and $a,b\in\R$ be such that $L_s=[a,b]\times\{y\}$.
  Choose $\eps=\eps_s>0$ and $\delta=\delta_s>0$ so small that the following conditions are satisfied:
  \begin{enumerate}[(a)]
    \item \label{P:EpsDelta1}$[x-2\delta, x+ 2\delta]\times [y-\eps, y+\eps] \subseteq \Int(E_s)$;
    \item \label{P:EpsDelta2}$16\delta + 4\eps < 2^{-\ord(s)}$;
    \item \label{P:EpsDelta3}$4\delta< \frac{1}{2}\ell(L_s)$;
    \item \label{P:EpsDelta4}$\frac{4\eps}{\delta} < 2^{-\ord(s)-3}$.
  \end{enumerate}
  Set
  \begin{equation}\label{E:defLs}
    \begin{gathered}
      L_{s\conc 0}\eqdef [a,x-\delta]\times\{y\}, \quad L_{s\conc 1}\eqdef [x-2\delta,x+2\delta]\times\{y+\eps\},  \\
      L_{s\conc 2}\eqdef [x-2\delta,x+2\delta]\times\{y-\eps\}, \quad L_{s\conc 3}\eqdef [x+\delta,b]\times\{y\},
    \end{gathered}
  \end{equation}
  and choose the rhombi $E_{s\conc i}\subseteq E_s$ according to condition \ref{C:podm2}, and so flat that $E_{s\conc i}\cap E_{s\conc j}=\emptyset$ for different $i,j\in \{0,1,2,3\}$ (satisfying \ref{C:podm3} and \ref{C:podm4}). Moreover, by making the rhombi sufficiently flat, let us ensure that:
  \begin{enumerate}[(a),resume]
    \item \label{P:EpsDelta5} $E_{s\conc 1}\subseteq \Int E_s^+$, $E_{s\conc 2}\subseteq \Int E_s^-$  (recall that $E_s^+$ and $E_s^-$ denote the top and bottom half of $E_s$);
    \item \label{P:EpsDelta6}setting $K$ to be the convex hull of the points $(x-\delta,y), (x-2\delta, y+\eps), (x+2\delta, y+\eps), (x+\delta, y)$, we have $K\cap \Int(E_{s\conc 0}\cup E_{s\conc 3}) = \emptyset$.
  \end{enumerate}

  \begin{figure}
    \centering
    \includegraphics{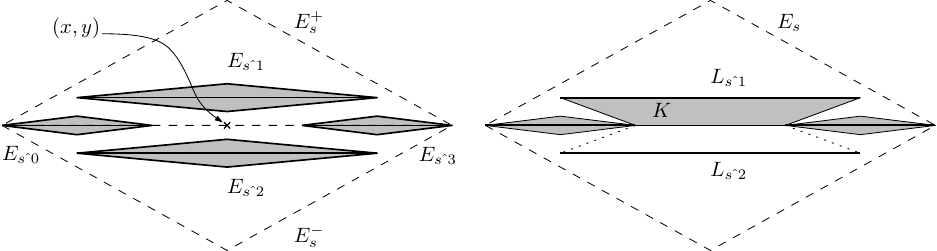}
    \caption{the choice of rhombi $E_{s\conc 0}, \ldots, E_{s\conc 3}$, and conditions \ref{P:EpsDelta5} and \ref{P:EpsDelta6}} \label{F:podminkaF}
  \end{figure}

  The choices made so far guarantee the satisfaction of \textbf{conditions \ref{C:podm2}--\ref{C:podm5}} (with \ref{C:podm2},\ref{C:podm3} and \ref{C:podm4} satisfied up to $s\conc 3$, the $\prec$-largest of the indices we want to treat now). In particular, condition \ref{C:podm5} is satisfied as $\ell(L_{s\conc 1}) = \ell(L_{s\conc 2}) = 4\delta < \frac{1}{2}\ell(L_s)$ by \ref{P:EpsDelta3}.
  \medskip

  Next we define the functions $f_s, F_s\colon \R^2\to\R$ by the following formulae where $f$, $f^\eps_\delta=f\circ R^\eps_\delta$ are from Lemma~\ref{L:funkce}, and $R^\eps_\delta$, $T_{(x,y)}$ are explained in Subsection~\ref{Prelim:curve}:
  \begin{equation}\label{E:definicefs}
    f_s\eqdef  \eps 2^{-\# \{i\setsep s(i)\in\{1,2\}\}} f^\eps_\delta \circ T_{(x,y)} \quad\text{ and } \quad F_s\eqdef F_{s-1}+f_s.
  \end{equation}
  One by one we shall verify conditions \ref{C:podm6}--\ref{C:podm11} for $s$.

  \castDk{Condition \ref{C:podm6}:} Since $F_s-F_{s-1}=f_s$, this condition is equivalent to $\|f_s\|_{[-1,1]^2}\leqslant 2^{-\ord(s)-3}$, and since $[-1,1]^2\subseteq [x-2,x+2]\times[y-2,y+2]$ (by the fact that $(x,y)\in L_s\subseteq E_s\subseteq [-1,1]^2$), it suffices to show
  \[\|f_s\|_{[x-2,x+2]\times[y-2,y+2]}\leqslant 2^{-\ord(s)-3},\quad\text{i.e.}\quad \| \eps f\circ R^\eps_\delta\|_{[-2,2]^2} \leqslant 2^{\# \{i\setsep s(i)\in\{1,2\}\}-\ord(s)-3}.\]
  Recalling that $f^\eps_\delta\eqdef f\circ R^\eps_\delta$, we see that $\max \abs{f^\eps_\delta} \bigl([-2\delta,2\delta] \times[-\eps,\eps]\bigr)= \max f \bigl([-2,2]\times[-1,1]\bigr) = 1$ (using that $f\geqslant 0$), and Lemma~\ref{L:funkce}~\ref{L:Claim3} implies $\Lip(f^\eps_\delta|_{A})=\frac{1}{\delta}$ where $A\eqdef [-2,2]^2\setminus(-2\delta,2\delta)\times(-\eps,\eps)$. Note also that $\delta<1$ (e.g. by \ref{P:EpsDelta2}). Using these facts together with \ref{P:EpsDelta4} we obtain the desired
  \begin{equation*}
    \| \eps f\circ R^\eps_\delta \|_{[-2,2]^2} =\eps \|  f^\eps_\delta \|_{[-2,2]^2} \leqslant \eps\Big(1+\frac{\sqrt{8}}{\delta}\Big) \leqslant \frac{4\eps}{\delta} \stackrel{\ref{P:EpsDelta4}}{<} 2^{-\ord(s)-3}\leqslant 2^{\# \{i\setsep s(i)\in\{1,2\}\}-\ord(s)-3}.
  \end{equation*}

  \castDk{Condition \ref{C:podm8}} is equivalent to $\Lip(f_s|_{\R^2\setminus (-1,1)^2})\leqslant 2^{-\ord(s)}$. Using Lemma~\ref{L:funkce}~\ref{L:Claim3} and the inclusion (see \ref{P:EpsDelta1}) $[x-2\delta, x+ 2\delta]\times [y-\eps, y+\eps] \subseteq \Int(E_s)\subseteq (-1,1)^2$ we obtain that

  \begin{align*}
    \Lip(f_s|_{\R^2\setminus (-1,1)^2}) &= \eps 2^{-\# \{i\setsep s(i)\in\{1,2\}\}}\cdot \Lip\!\Big(\!\big(f\circ R^\eps_\delta \circ T_{(x,y)}\big)|_{\R^2\setminus (-1,1)^2}\Big) \\
     &= \eps 2^{-\# \{i\setsep s(i)\in\{1,2\}\}}\cdot\frac{1}{\delta}\\
     &\leqslant\frac{\eps}{\delta} \stackrel{\ref{P:EpsDelta4}}{<} 2^{-\ord(s)-5}.
  \end{align*}

  \castDk{Condition \ref{C:podm7}} We verify this by induction. To that end, let us first consider the case $s=\emptyset$; then $F_{s-1}=G$ is locally convex outside $L_\emptyset$, and to see that $F_\emptyset=G+f_\emptyset$ ($f_\emptyset$ is defined by \eqref{E:definicefs}) is indeed locally convex on the complement of $L_{(0)}\cup L_{(1)}\cup L_{(2)}\cup L_{(3)}$ is an easy task, very similar to what follows for $s\succ \emptyset$:

  In the case  $s\neq\emptyset$ recall that $F_s= F_{s-1}+f_s$ where $F_{s-1}$ is locally convex on
  \[\R^2 \setminus\Big( \bigcup_{s-1\prec r\preccurlyeq (s-1)\conc 3} L_r \Big) \]
  by the induction hypothesis \ref{C:podm7}. Note that the succession of indices is as follows:
  \[\ldots\prec  s-1 \prec s \prec \ldots \prec (s-1)\conc 0 \prec \ldots \prec (s-1)\conc 3 \prec s\conc 0 \prec \ldots \prec s\conc 3 \prec \ldots.\]
  Lemma~\ref{L:funkce} \ref{L:Claim2} yields that $f_s$ is locally convex on $\R^2\setminus (L_{s\conc 1}\cup L_{s\conc 2})$ (this is immediate from the definitions of $L_{s\conc i}$, $i\in \{0,1,2,3\}$ and $f_s$). Considering that $L_{s\conc 0}\cup L_{s\conc 3}\subseteq L_s$, the function $F_s$ is therefore locally convex on
  \[\R^2 \setminus\Big( \bigcup_{s-1\prec r\preccurlyeq (s-1)\conc 3} L_r \cup (L_{s\conc 1}\cup L_{s\conc 2})\Big) = \R^2 \setminus\Big( \bigcup_{s-1\prec r\preccurlyeq s\conc 3} L_r \Big)= \R^2 \setminus\Big(L_s\cup \bigcup_{s\prec r\preccurlyeq s\conc 3} L_r \Big). \]
  Our goal is to get rid of $L_s$ on the right-hand side above. To that end, recalling \eqref{E:defLs} and the choice of $\delta$ just above that equation, let $(x,y)$ be the center of the horizontal line segment $L_s$. Then $L_s= L_{s\conc 0}\sqcup(x-\delta,x+\delta)\times\{y\}\sqcup L_{s\conc 3}$ where by $\sqcup$ we mean disjoint union. Thus we see that $L_s$ is covered by $\bigcup_{s\prec r\preccurlyeq s\conc 3} L_r$ up to the points of $(x-\delta,x+\delta)\times\{y\}$, so these are the only points we need to treat (in this step); more precisely, we need to show that each of those points has a neighbourhood wherein $F_s$ is convex.

  By the induction hypothesis  \ref{C:podm11} for $F_{s-1}$ and $r=s$, given any two points $A\in \Int E_s^-$ and $B\in \Int E_s^+$, we have
  \begin{equation}\label{E:KonkZlom}
    \frac{\partial F_{s-1}}{\partial y} (A) - \frac{\partial F_{s-1}}{\partial y} (B) = 2^{1-\# \{i\setsep s(i)\in\{1,2\}\}}.
  \end{equation}
  Clearly, the points of $(x-\delta,x+\delta)\times \{y\}$ are the only points of
  \[\R^2 \setminus\Big( \bigcup_{s\prec r\preccurlyeq s\conc 3} L_r \Big)\]
  that do not have a neighbourhood of convexity of $F_{s-1}$ as there is a ``concave break'' expressed precisely by \eqref{E:KonkZlom}.
  By \eqref{E:definicefs} and Lemma~\ref*{L:funkce} \ref{L:Claim5}, for any points $A\in X(f_s)\cap E_s^-$ and $B\in X(f_s)\cap E_s^+$ (see the Lemma for the definition of $X(f_s)$),
  \[\frac{\partial f_s}{\partial y} (B)-\frac{\partial f_s}{\partial y} (A)=2\cdot\eps 2^{-\# \{i\setsep s(i)\in\{1,2\}\}} \cdot\frac{1}{\eps} = 2^{1-\# \{i\setsep s(i)\in\{1,2\}\}}.\]
  This fact and \eqref{E:KonkZlom} imply
  \[\frac{\partial F_{s}}{\partial y} (A) - \frac{\partial F_{s}}{\partial y} (B) = \frac{\partial F_{s-1}}{\partial y} (A) - \frac{\partial F_{s-1}}{\partial y} (B) - \Bigl( \frac{\partial f_s}{\partial y} (B)-\frac{\partial f_s}{\partial y} (A)\Bigr) = 0.\]
  As a result, $\frac{\partial F_s}{\partial y}$ is constant in $X(f_s)\cap E_s = X(f_s)$. Since $f_s$ is affine on $X(f_s)\cap E_s^-$ and on $X(f_s)\cap E_s^+$ (Lemma~\ref{L:funkce}~\ref{L:Claim4}), and $F_{s-1}$ is locally convex in each of these sets, we can conclude that the sum $F_s=F_{s-1}+f_s$ is convex in a neighbourhood of every point of $(x-\delta,x+\delta)\times \{y\}$.

  \castDk{Condition \ref{C:podm11}} is the last one concerning the function $F_s$. First, assume $s\neq\emptyset$; we comment on the other case below. By the induction hypothesis, $F_{s-1}$ satisfies
  for all $s-1\prec r\preccurlyeq (s-1)\conc 3$, $A\in\Int E_r^-$ and $B\in\Int E_r^+$,
  \begin{equation}\label{E:podm11rozdilDer}
    \frac{\partial F_{s-1}}{\partial y} (A) - \frac{\partial F_{s-1}}{\partial y} (B) = 2^{1-\# \{i\setsep r(i)\in\{1,2\}\}}.
  \end{equation}
  Lemma~\ref{L:funkce} \ref{L:Claim6} gives that $\frac{\partial f_s}{\partial y}=0$ outside of $\overline{X(f_s)}\subseteq [x-2\delta,x+2\delta]\times [y-\eps,y+\eps]\subseteq E_s$ (the last inclusion is by \ref{P:EpsDelta1}), so clearly $F_s$ satisfies \eqref{E:VelikostZlomuPodm} for all $s\prec r\preccurlyeq (s-1)\conc3$ because all the corresponding $E_r$'s are disjoint from $E_s$ (by \ref{C:podm3} and \ref{C:podm4}); we are left to consider the cases $r=s\conc i$, $i\in \{0,1,2,3\}$: First we assume $i\in\{0,3\}$. Observe that then the number of 1's and 2's in $r=s\conc i$ is the same as in $s$. Since, by \ref{P:EpsDelta6} and symmetry, we have $\Int(E_{s\conc i})\cap \overline{X(f_s)}=\emptyset$, we obtain the conclusion in the same way as above: Indeed, neither side of equation~\eqref{E:podm11rozdilDer} changes by passing from $s-1$ to $s$ and from $r=s$ to $r=s\conc i$.

  Assuming $i\in\{1,2\}$, we shall deal only with the case $r=s\conc 1$, the proof for the other case being analogous.
  Note that $\Int E_{s\conc 1}^- \subseteq X(f_s)$ as follows, in particular, from \ref{P:EpsDelta5}: Indeed, if this were not the case, then $E_{s\conc 1}$ would not be ``flat enough'' to be contained in $\Int E_s^+$ (see also Figure~\ref{F:podminkaF}). Now, take arbitrary two points $A\in \Int E_{s\conc 1}^- \subseteq X(f_s)$ and $B\in \Int E_{s\conc 1}^+$; then $B\notin \overline{X(f_s)}$, so $\frac{\partial f_s}{\partial y}(B)=0$.
  Since $A\in E_s^+ \cap X(f_s)$, Lemma~\ref{L:funkce}~\ref{L:Claim5} (with $A$ replaced by $B$) and \eqref{E:definicefs} yield $\frac{\partial f_s}{\partial y}(A)=\eps 2^{-\# \{i\setsep s(i)\in\{1,2\}\}}\cdot\frac{1}{\eps}$. Using the facts that $A,B\in E_{s\conc 1}\subseteq \Int E_s^+$ and that $\frac{\partial F_{s-1}}{\partial y}$ is constant in $\Int E_s^+$ (as follows immediately from \eqref{E:podm11rozdilDer} with $r$ replaced by $s$), we obtain
  \begin{equation*}
    \frac{\partial F_s}{\partial y}(A)-\frac{\partial F_s}{\partial y}(B)=\frac{\partial f_s}{\partial y}(A)-\frac{\partial f_s}{\partial y}(B)=2^{-\# \{i\setsep s(i)\in\{1,2\}\}}=2^{1-\# \{i\setsep r(i)\in\{1,2\}\}},
  \end{equation*}
  as required.

  Now, if $s=\emptyset$, the proof is just a simpler version of the above. We have $F_{-1}=G$ instead of $F_{s-1}$ and $r=\emptyset$ instead of $s-1\prec r\preccurlyeq (s-1)\conc 3$. The constancy of $\frac{\partial G}{\partial y}$ in $\Int E_s^+$ is now a trivial consequence of the definition, not of the induction hypothesis. We have $F_\emptyset = G+f_\emptyset$ and need to check that $F_\emptyset$ satisfies \ref{C:podm11} for $\emptyset\prec r \preccurlyeq \emptyset\conc 3$, i.e. for $r\in\{(0),(1),(2),(3)\}$.  Except for these minor differences the proof is the same.
  \bigskip

  Finally, to conclude the induction step, we aim to prove the remaining conditions with the following definition of the continuous curve $\varphi_s$. Recall that $\varphi_{-1}\colon [0,1]\to\R^2$ is the normalized parametrization of $L_\emptyset$. At the current step $s$ of the construction, we still write $(x,y)$ for the center of $L_s = [a,b]\times \{y\}$. By the induction hypothesis \ref{C:podm12}, $L_s\subseteq \langle\varphi_{s-1}\rangle$ (if $s=\emptyset$, then this inclusion follows directly from the definition of $\varphi_{-1}$ and $L_\emptyset$). Therefore there are $c,d\in[0,1]$ such that $\varphi_{s-1}(c)=(x-2\delta,y)$ and $\varphi_{s-1}(d)=(x+2\delta,y)$ since $(x-2\delta,y), (x+2\delta,y) \in L_s$ (e.g. by \ref{P:EpsDelta3}). Let us note that, by \ref{C:podm15} (or by definition in the case $s=\emptyset$), $c<d$, and also that $\varphi_{s-1}([c,d]) = [x-2\delta,x+2\delta]\times\{y\}\subseteq L_s$. Now set
  \[\varphi_s = \varphi_{s-1} \spoj{c}{d}{\eps} \psi,\]
  where $\psi\colon [0,1]\to\R^2$ is the normalized parametrization of the broken line consisting of line segments $[A,B]$, $[B,C]$, $[C,D]$, $[D,E]$, $[E,F]$, $[F,G]$, $[G,H]$ where $A=(-2,0)$, $B=(-1,0)$, $C=(-2,1)$, $D=(2,1)$, $E=(-2,-1)$, $F=(2,-1)$, $G=(1,0)$, $H=(2,0)$; we shall assume that $\psi(0)=A$, $\psi(1)=H$ (and that $\psi$ is $1$-to-$1$). For a geometric idea, note that $\conv(\langle\psi\rangle) = [-2,2]\times [-1,1]$.

  \begin{figure}
    \centering
    \includegraphics[width=0.45\textwidth]{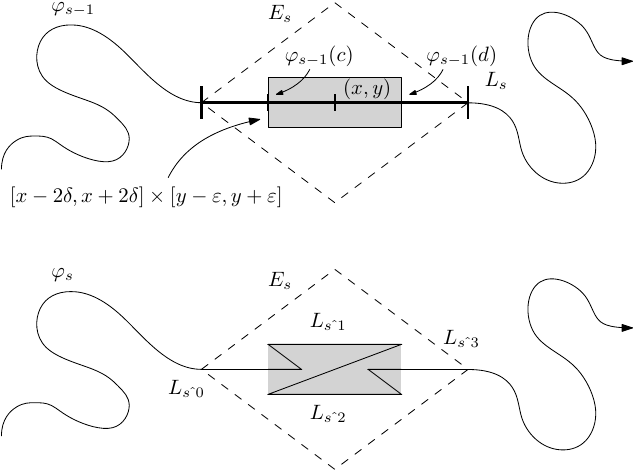}
    \caption{\label{OBR:Konstrukce}Curve construction.}
  \end{figure}

  In other words, to define $\varphi_s$, we remove from $\varphi_{s-1}$ the part that maps onto $[x-2\delta,x+2\delta]\times\{y\}$ and replace it by the affine transformation of $\psi$ whose image fits exactly into the rectangle $[x-2\delta,x+2\delta]\times[y-\eps,y+\eps]$;  \textbf{conditions \ref{C:podm16}, \ref{C:podm15}} follow immediately. \textbf{Condition \ref{C:podm13}} is an obvious consequence of:
  \begin{itemize}
    \item $\varphi_s|_{[0,1]\setminus (c,d)} = \varphi_{s-1}|_{[0,1]\setminus (c,d)}$;
    \item $\varphi_s([c,d]), \varphi_{s-1}([c,d]) \subseteq [x-2\delta,x+2\delta]\times[y-\eps,y+\eps]$;
    \item $\diam([x-2\delta,x+2\delta]\times[y-\eps,y+\eps])<4\delta+2\eps<2^{-\ord(s)}$ by \ref{P:EpsDelta2}.
  \end{itemize}

  \castDk{Conditions \textbf{\ref{C:podm12}} and \textbf{\ref{C:podm17}}:} Let us show first that $L_r\subseteq \langle \varphi_s \rangle$ for all $s\prec r\preccurlyeq s\conc 3$. If $s=\emptyset$, we consider $r\in\{(0),(1),(2),(3)\}$; if $s\neq \emptyset$, then we have $\varphi_{s-1}([c,d]) \subseteq L_s$, and so for indices $s\prec r \preccurlyeq (s-1)\conc 3$ we have (by the induction hypothesis) $L_r\subseteq \varphi_{s-1}([0,1]\setminus (c,d))=\varphi_s([0,1]\setminus (c,d))\subseteq \langle\varphi_s\rangle$. Therefore, we just have to check the indices $r\in\{s\conc 0, s\conc1,s\conc2,s\conc3\}$; of course, these are exactly the cases that need to be checked also for $s=\emptyset$, so the following works for any $s\in\IND$.

  It is clear from the definitions that $L_{s\conc i}\subseteq \langle\varphi_s\rangle$, $i\in\{1,2\}$, with $L_{s\conc 1}$ corresponding to $[C,D]$ and $L_{s\conc 2}$ to $[E,F]$. As for $i\in\{0,3\}$, note that (by \eqref{E:defLs}) $L_{s\conc 0}= [a,x-2\delta)\times\{y\} \cup [x-2\delta,x-\delta]\times\{y\}$. But the first part is covered by the part of $\varphi_{s-1}$ that was left unchanged, while the second part is covered by the modified part of the curve that corresponds to the segment $[A,B]$ in $\langle\psi\rangle$. Thus $L_{s\conc 0}\subseteq \langle\varphi_s\rangle$, and an analogous argument shows the same for $L_{s\conc 3}$.

  It is easy to see (cf. Figure~\ref{OBR:Konstrukce}) that the non-horizontal maximal line segments contained in $\langle\varphi_s\rangle\cap E_s$ (namely the ones corresponding to $[B,C]$, $[D,E]$ and $[F,G]$) are pairwise disjoint, and also disjoint from $\bigcup_{i=0}^3 \Int(E_{s\conc i})$. Since, by \ref{C:podm3} and \ref{C:podm4}, the sets $E_r$, $r\in\{s\conc 0, s\conc1,s\conc2,s\conc3\}$, are pairwise disjoint, it follows that indeed the only part of $\varphi_s$ contained in $E_r$ is exactly $L_r$, i.e. we get \ref{C:podm12}. Moreover, it is now clear that $\varphi_s$ is 1-to-1, that is, \ref{C:podm17} holds.

  \castDk{Condition \ref{C:podm14POSLEDNI}}, finally, follows easily from the construction and \ref{P:EpsDelta2}.
  \bigskip

  Having finished the construction by recursion, we now set
  \[C= \bigcup_{\alpha \in \Sigma_4} \bigcap_{n=0}^\infty E_{\alpha|n}, \quad F=\lim_{n\to\infty} F_{s_n}\quad\text{ and }\quad \varphi = \lim_{n\to\infty} \varphi_{s_n}\]
  and are left to prove the following claims. (Recall that $s_n$ is the enumeration of $\IND$ for which $\ord(s_n)=n$, $n\in\omega$.)
  \begin{enumerate}[(I)]
    \item \label{C:1} The set $C$ is a discontinuum.
    \item \label{C:2} $\varphi_{s_n}\rightrightarrows \varphi$ on $[0,1]$;
    \item \label{C:3} $C\subseteq \langle\varphi \rangle$;
    \item \label{C:4} $\HH^1(\langle\varphi\rangle)<\infty$;
    \item \label{C:5} $F_{s_n} \rightrightarrows F$ locally on $\R^2$;
    \item \label{C:6} $F$ is locally convex on $\R^2\setminus C$;
    \item \label{C:7} $F$ is not convex on $\R^2$.
  \end{enumerate}

  \castDk{Claim \ref{C:1}}: We shall take advantage of the following equality (which will be of use later as well):
  \begin{equation}\label{E:SuslinMonot}
    C=\bigcup_{\alpha \in \Sigma_4} \bigcap_{n=0}^\infty E_{\alpha|n} =  \bigcap_{n=0}^\infty \bigcup_{\alpha \in \Sigma_4} E_{\alpha|n} = \bigcap_{n=0}^\infty \bigcup_{s \in \Sigma_4^n} E_{s}.
  \end{equation}
  Of course, here the claim is the equality in the middle, with the left one being just the definition of $C$ and the one on the right being trivial. So assume $x$ is an element of the set on the left-hand side, that is there exists $\beta\in \Sigma_4$ such that for all $n$, $x\in E_{\beta|n}$. Then, obviously, $x\in \bigcup_{\alpha \in \Sigma_4}E_{\alpha|n}$ for all $n$, whence $x$ is an element of the right-hand side. Conversly, if $x$ belongs to the right-hand side, we have that $x\in \bigcup_{s\in \Sigma_4^n}E_{s}$ for all $n$. Conditions \ref{C:podm3} and \ref{C:podm4} imply that for each $n$ there is exactly one $r_n\in\Sigma_4^n$ with $x\in E_{r_n}$ and that the $r_n$'s are linearly ordered by the tree order of $\IND$ (i.e. for any $m,n$, either $r_n$ extends $r_m$ or vice versa). Defining the sequence $\alpha\in\Sigma_4$ by
  $\alpha|n = r_n$ for all $n\in\omega$ (i.e. $\alpha$ is the sequence that extends all $r_n$'s), we have $x\in \bigcap_{n=0}^\infty E_{\alpha|n}$.

  It follows directly from \eqref{E:SuslinMonot} that $C$ is closed as $\bigcup_{s\in \Sigma_4^n}E_s$ is a finite union of closed sets (for all $n$). Since, by \ref{C:podm4}, \ref{C:podm5} and \ref{C:podm2}, we have $E_{\alpha|0}\supseteq E_{\alpha|1}\supseteq \ldots$ and $\diam(E_{\alpha|n})\to 0$ as $n\to\infty$ (and the sets $E_s$ are all closed), the intersection $\bigcap_{n=0}^\infty E_{\alpha|n}$ contains exactly one point for each $\alpha \in \Sigma_4$; in particular, $C$ is nonempty. To see that $C$ is totally disconnected, consider two points $x,y\in C$, $x\neq y$. By the above, there are distinct $\alpha, \beta\in \Sigma_4$ such that $\{x\}=\bigcap_{n=0}^\infty E_{\alpha|n}$ and $\{y\}=\bigcap_{n=0}^\infty E_{\beta|n}$; since $\alpha\neq \beta$, there is $n$ such that $\alpha|n\neq \beta|n$. By \ref{C:podm3}, $E_{\alpha|n}\cap \bigcup_{s\in \Sigma_4^n\setminus\{\alpha|n\}} E_s =\emptyset$, and by the fact that $C\subseteq \bigcup_{s\in \Sigma_4^n} E_s$, we see that $x$ and $y$ must be in different components of $C$. To see that $C$ is perfect, take arbitrary $x\in C$ and $\eps>0$. We find the sequence $\alpha\in\Sigma_4$ for which $\{x\}=\bigcap_{n=0}^\infty E_{\alpha|n}$. Since $\diam(E_{\alpha|n})\to 0$, we can take $N\in\omega$ such that $\diam(E_{\alpha|N})<\eps$, and we set $\beta$ to be one of the three elements in $\Sigma_4$ satisfying $\beta(N+1)\neq \alpha(N+1)$ and $\beta(n)=\alpha(n)$ for all $n\in\omega\setminus\{N+1\}$. Taking the point $y$ from $\{y\}=\bigcap_{n=0}^\infty E_{\beta|n}$, we see that $y\neq x$ and $\abs{x-y}\leqslant\diam(E_{\alpha|N})<\eps$.

  \castDk{Claim \ref{C:2}} is a simple consequence of \ref{C:podm13}. Indeed, denote $\varphi_n\eqdef \varphi_{s_n}$ (so $\varphi_{\ord(s)} = \varphi_s$).
  Given arbitrary $\eps>0$, we find $n_0$ such that $2^{-n_0}< \eps$. Then, for any $m,n> n_0$ with $m<n$, we have
  \[\|\varphi_{n} - \varphi_{m}\| \leqslant \sum_{i=m+1}^{n}\|\varphi_{i-1} - \varphi_{i}\|< \sum_{i=m+1}^{n} 2^{-i}<2^{-n_0}<\eps.\]
  Thus, the sequence $\{\varphi_n\}_{n=0}^\infty=\{\varphi_{s_n}\}_{n=0}^\infty$ is uniformly Cauchy. Since, by \ref{C:podm16}, all the curves $\varphi_n$ are continuous, there is a continuous limit $\varphi$ and \ref{C:2} holds.


  \castDk{Claim \ref{C:3}} is a consequence of the following proposition:
  \begin{equation}\label{E:ToShowIII}
    \forall \alpha\in \Sigma_4\; \forall n\in\omega\colon E_{\alpha|n}\cap \langle\varphi\rangle\neq\emptyset.
  \end{equation}
  Assuming this to be true, for any $\alpha\in \Sigma_4$ we have by compactness that $\bigcap_{n=0}^\infty E_{\alpha|n}\cap\langle\varphi\rangle\neq\emptyset$. Since, by the above, $\bigcap_{n=0}^\infty E_{\alpha|n}$ is a singleton, we in fact have $\bigcap_{n=0}^\infty E_{\alpha|n} \subseteq \langle\varphi\rangle$, whence $C\subseteq \langle\varphi\rangle$.

  Let us verify \eqref{E:ToShowIII}. By \ref{C:podm2} and \ref{C:podm3} we see for arbitrary $s\in\IND$ that $L_{s\conc i}\subseteq E_{s\conc i}\subseteq E_s$ ($i\in \{0,1,2,3\}$), and by \ref{C:podm12} $L_{s\conc i}\subseteq \langle \varphi_s\rangle$. Hence, $L_{s\conc i}\subseteq E_s \cap \langle\varphi_s\rangle$, and so $E_s \cap \langle\varphi_s\rangle\neq \emptyset$. Now, fix arbitrary $\alpha\in \Sigma_4$ and $n\in\omega$. Then for any $m\geqslant n$ we obtain $E_{\alpha|n} \cap \langle\varphi_{\alpha|m}\rangle \supseteq E_{\alpha|m} \cap \langle\varphi_{\alpha|m}\rangle \neq \emptyset$ by the above (putting $s=\alpha|m$), so $E_{\alpha|n}\cap \langle\varphi_{\alpha|m}\rangle\neq\emptyset$ for any $m\geqslant n$. The fact that $E_{\alpha|n}\cap\langle\varphi\rangle \neq\emptyset$ is now a simple consequence of compactness and the (obvious from \ref{C:2}) fact that $\varphi_{\alpha|m}\rightrightarrows \varphi$: Indeed, both $E_{\alpha|n}$ and $\langle\varphi\rangle$ are compact so if they were disjoint, we would have $\delta \eqdef \dist(E_{\alpha|n}, \langle\varphi\rangle) >0$. By uniform convergence, there exists $m$ such that $\| \varphi_{\alpha|m} - \varphi \|<\delta$. But then $ E_{\alpha|n} \cap \langle \varphi_{\alpha|m} \rangle  = \emptyset$, a contradiction. This proves the claim.

  \castDk{Claim \ref{C:4}:} First we observe that \ref{C:2} implies that $\langle \varphi_n \rangle$ converges to $\langle\varphi\rangle$ in the Hausdorff metric. Moreover, from \ref{C:podm14POSLEDNI} we easily obtain that for each $N\in \N$,
  \[\HH^1(\langle\varphi_N\rangle)=\ell(\varphi_N)\leqslant \ell(\varphi_{-1})+ 2^{0}+2^{-1}+2^{-2}+\ldots + 2^{-N} <2+\sum_{i=0}^{\infty} 2^{-i}= 4.  \]
  Hence we can apply Theorem~\hyperref[T:Golab]{G} to obtain $\HH^1(\langle\varphi\rangle)\leqslant 4$.

  \castDk{Claim \ref{C:5}:} Take arbitrary $s\in \IND$, $R>1$ and $x\in B((0,0), R)\setminus (-1,1)^2$. Let $y\in\partial [-1,1]^2$ be the nearest point of $[-1,1]^2$ to $x$ (if $x\in [-1,1]^2$, then, of course, we have $y=x$). Using \ref{C:podm6} and \ref{C:podm8} we then obtain
  \begin{align*}
    \abs{F_s(x)-F_{s-1}(x)} & \leqslant \abs{(F_s - F_{s-1})(x)-(F_s - F_{s-1})(y)} + \abs{F_s(y)-F_{s-1}(y)} \\
     & \leqslant \Lip\big((F_s-F_{s-1})|_{\R^2\setminus (-1,1)^2}\big)\cdot\abs{x-y}+ \|F_s-F_{s-1}\|_{[-1,1]^2}\\
     & \leqslant 2^{-\ord(s)}\cdot R + 2^{-\ord(s)-3} < 2^{-\ord(s)}(R+1).
  \end{align*}
  It easily follows from this and \ref{C:podm6} that the sequence $F_{s_n}$ is uniformly Cauchy on $B((0,0),R)$, so it converges uniformly on that set. Since this holds for any $R$, we obtain the desired conclusion.

  \castDk{Claim \ref{C:6}:} We want to show that each point of $\R^2\setminus C$ has a neighbourhood wherein $F$ is convex. By the last expression of $C$ in \eqref{E:SuslinMonot} we see that a given point $x\in\R^2$ lies outside of $C$ if and only if there is $n\in\omega$ such that
  \[x\notin \bigcup_{s\in \Sigma_4^n} E_s\Eqdef\tilde{E}.\]
  The set $\tilde{E}$ is closed, so there is $r>0$ such that $B(x,r)\cap \tilde{E}=\emptyset$. Consider the index $s_0=(3,3,\ldots, 3)\in \Sigma_4^{n-1}$; by \ref{C:podm7}, the function $F_{s_0}$ is locally convex in $\R^2\setminus \tilde{E}\supseteq B(x,r)$, so it is convex in $B(x,r)$. However, it is easy to see from conditions \ref{C:podm3} and \ref{C:podm4} that for each $s\succ s_0$,
  \[\tilde{E}_s \eqdef  \bigcup_{s\prec r \preccurlyeq s\conc 3} E_r \subseteq \tilde{E}.\]
  Hence, using \ref{C:podm7} again, we see that all the functions $F_s$, $s\succ s_0$, are convex in $B(x,r)$. Therefore $F$, being the limit of $F_{s_n}$, is also convex in $B(x,r)$.

  \castDk{Claim \ref{C:7},} the fact that $F$ is not convex in $\R^2$, is the last we are left to prove. By definition (recall that $F_{\emptyset-1} = G$),
  \begin{equation*}
    F=\lim_{n\to\infty} F_{s_n} = G+\sum_{n=0}^{\infty} (F_{s_n}- F_{s_n-1}).
  \end{equation*}
  Given any $x\in[-1,1]^2$, condition \ref{C:podm6} yields
  \begin{equation}\label{E:sumaOdhad}
    \Bigl|\sum_{n=0}^{\infty} \bigl(F_{s_n}(x)- F_{s_n-1}(x)\bigr)\Bigr|\leqslant\sum_{n=0}^{\infty}\|F_{s_n}-F_{s_n-1}\|_{[-1,1]^2}\leqslant  \sum_{n=0}^{\infty} 2^{-n-3}=\frac{1}{4}.
  \end{equation}
  We thus see, for each $x\in[-1,1]^2$, that $\abs{F(x)-G(x)}\leqslant 1/4$; in particular (by \eqref{E:GjeNekonv}), $F(0,1)\leqslant 1/4$, $F(0,0)\geqslant 3/4$ and $F(0,-1)\leqslant 1/4$, and $F$ is not convex.  This concludes the proof of the theorem.
\end{proof}
